\documentclass[reqno,11pt,oneside]{amsart}

\usepackage{amsthm,amsmath,amssymb}
\usepackage{subfigure,graphicx,verbatim,longtable, epic,eepic,stmaryrd,rotating, xcolor, bm}

\usepackage{enumerate}

\usepackage[colorlinks]{hyperref}
\hypersetup{colorlinks = true, allcolors = blue}
\usepackage{extarrows}
\usepackage[all]{xy}
\usepackage[margin=1in]{geometry}
\newgeometry{left=3.18cm, right=3.18cm, top=2.54cm, bottom=2.54cm}

\usepackage{pgfplots,tikz}
\usepackage{xkeyval,tkz-base,tikz-3dplot}
\usetikzlibrary{arrows,calc,shapes,automata,backgrounds,petri,positioning,fadings,decorations.pathreplacing, spy, intersections}
\tikzset{>=stealth}
\usetikzlibrary{external}
\usetikzlibrary{decorations.markings}
\usetikzlibrary{lindenmayersystems}
\tikzset{
external/system call={
	xelatex \tikzexternalcheckshellescape
	-halt-on-error -interaction=batchmode --shell-escape --enable-write18
	-jobname "\image" "\texsource"}
	}
	\def\nextAngle{0}
	\tikzset{
next angle/.style={
	in=#1+180, out=\nextAngle,
	prefix after command={\pgfextra{\def\nextAngle{#1}}}	},
start angle/.style={
	out=#1, nangle=#1,	},
nangle/.code={
	\def\nextAngle{#1}	}
	}
	\usepackage{etoolbox}
	\AtBeginEnvironment{tikzcd}{\tikzexternaldisable}
	\AtEndEnvironment{tikzcd}{\tikzexternalenable}
	
	\theoremstyle{plain}

	\newtheorem{thm}{Theorem}[section]
	\newtheorem{conj}{Conjecture}
	\newtheorem{lemma}[thm]{Lemma}
	\newtheorem{cor}[thm]{Corollary}
	\newtheorem{prop}[thm]{Proposition}

	\theoremstyle{definition}
	\newtheorem{example}[thm]{Example}
	\newtheorem{mydef}[thm]{Definition}
	\newtheorem{notation}[thm]{Notation}

	\theoremstyle{remark}

	\newtheorem*{namedtheorem}{\theoremname}
	\newcommand{\theoremname}{testing}
	
\usepackage{arydshln, extarrows}
\usepackage{mathdots}

\def\bbz{\mathbb{Z}}
\def\bbq{\mathbb{Q}}
\def\bbr{\mathbb{R}}

\def\bbf{\mathbb{F}}
\def\bbt{\mathbb{T}}

\def\mfd{\mathfrak{D}}

\newcommand{\dbar}{d\kern-3.8pt\bar{\phantom{q}}\kern-1.2pt}

\newcommand{\Xm}{\overline{X}}
\newcommand{\Ym}{\overline{Y}}
\newcommand{\Zm}{\overline{Z}}

\newcommand{\rk}{{\rm rank}}

\newcommand{\sgn}{\text{sgn}}

\newcommand{\hfkhat}{\widehat{HFK}}

\title{The next-to-top term of knot Floer homology of (1,1) knots}

\author{Xiliu Yang}
\address{School of Mathematics and Computational Science, Xiangtan University, Xiangtan, Hunan Province, 411105, P. R. China}
\email{yangxiliu@xtu.edu.cn}
\date{\today}

\begin{document}

\maketitle

\begin{abstract}
	For every nontrivial (1,1) knot $K\subset S^3$ of genus $g$, we prove that, for each $ m \in \bbz $,
	$$ \rk \hfkhat_{m-1} (K,g-1) \geq \rk \hfkhat_m (K,g), $$
	and the inequality is strict for at least one $m$ if $K$ is nonfibered. We further establish the inequality
	$$ \rk\hfkhat (K,g-2)\geq \min\{\rk\hfkhat (K,g)-1,2\}, $$
	and give examples showing that both bounds are sharp. As an application, we derive a fiberedness criterion in terms of the Alexander polynomial and the diagram parameters.
\end{abstract}
	
\section{introduction}

Knot Floer homology, introduced independently by Ozsváth and Szabó \cite{OS04b} and Rasmussen \cite{Ras03}, is a powerful invariant of knots and links. For a knot $ K $ in $ S^3 $, the hat version with coefficients in $ \bbf_2 $ is a bigraded vector space
$$ \hfkhat (K) =\bigoplus_{m, j\in\bbz} \hfkhat_m(K,j), $$
where $ m $ and $j$ denote the Maslov and Alexander gradings, respectively. For each $j\in\bbz$, write
$$ \hfkhat (K,j) =\bigoplus_{m\in\bbz} \hfkhat_m(K,j). $$
One of the fundamental properties of knot Floer homology is that it categorifies the Alexander polynomial \cite{OS04b, Ras03}:
$$ \Delta_K(t) = \sum_{m,j\in\bbz} (-1)^m\dim \hfkhat_m(K,j)t^j. $$
In particular, the absolute value of each coefficient of the Alexander polynomial gives a lower bound for the rank of knot Floer homology in the corresponding Alexander grading.

The top Alexander grading of knot Floer homology encodes fundamental topological properties of the knot. Let $g $ denote the Seifert genus of $K$. Ozsváth and Szabó \cite{OS04a} proved that
$$ g=\max \{j \,|\, \hfkhat(K,j) \neq 0\}. $$
Moreover, knot Floer homology detects fiberedness \cite{Gh08,Ni07}: 
$$ K \text{ is fibered if and only if } \dim \hfkhat (K,g)=1. $$
While the top Alexander grading detects both the genus and fiberedness of a knot, less is known about the topological information carried by the lower Alexander gradings. 
Baldwin and Vela-Vick \cite{BVV18} proved that the next-to-top term of knot Floer homology is nontrivial for every fibered knot of positive genus. They further asked whether this nonvanishing result holds for every nontrivial knot in $S^3$. 
Sivek asked whether the following stronger inequality holds.
\begin{conj}\cite[Question 1.13]{BVV18}\label{conj}
	For every nontrivial knot $K\subset S^3$ of genus $ g $,
	$$ \dim\hfkhat (K,g-1) \geq \dim\hfkhat (K,g). $$
\end{conj}

Several cases have been established.
Ni \cite{Ni22b} proved a Maslov-graded version of the conjecture over $\bbq $ under the assumption that the top term is supported in a single Maslov parity.
For Floer-thin knots, the conjecture follows from Petkova’s decomposition of the knot Floer complex \cite{Pet13}. 
Moreover, equality holds for nontrivial L-space knots \cite{HW18} and prime positive braid knots \cite{CH26}, since in both cases the top two Alexander gradings have rank one.
Chen \cite{Chen25} verified the conjecture for knots that are closures of 3-braids. 
More recently, Binns and Wan \cite{BW26} established the conjecture for knots with $w$-avoiding exteriors, and Zhu \cite{Zhu26} proved it for knots whose oriented or unoriented $U$-torsion order is one.

In this paper, we study Conjecture \ref{conj} for (1,1) knots, namely, knots admitting a genus-one doubly pointed Heegaard diagram. 
Our results are stated with coefficients in $ \bbz $.
\begin{thm}\label{thm:main1}
	Let $K\subset S^3$ be a nontrivial (1,1) knot of genus $g$. Then, for each Maslov grading $ m \in\mathbb Z $,
	$$ \rk \hfkhat_{m-1} (K,g-1) \geq \rk\hfkhat_m (K,g). $$
	Moreover, if $K$ is not fibered, then the inequality is strict for at least one $m \in \bbz $.
\end{thm}

Very recently, Wang \cite{Wang26} proved a Maslov-graded version of Conjecture \ref{conj} for all nontrivial knots in $S^3$ over an arbitrary field. This result covers the inequality in Theorem \ref{thm:main1}.
Our main interest lies in nonfibered knots, since the fibered case follows directly from \cite[Theorem 1.1]{BVV18}. When $K$ is a nonfibered (1,1) knots, our argument shows that the inequality in Theorem \ref{thm:main1} is strict in at least one Maslov grading. Summing over all Maslov gradings, we obtain
\begin{equation}\label{eq:strict1}
	\rk \hfkhat (K,g-1) \geq \rk \hfkhat (K,g) + 1.
\end{equation}
In particular, a nontrivial (1,1) knot $K$ is fibered whenever $ \rk \hfkhat (K,g-1) \leq 2 $.
We note that the inequality \eqref{eq:strict1} need not hold for arbitrary nonfibered knots in $S^3$ (see \cite[Corollary 1.3]{Hed05}).

Theorem \ref{thm:main1} also implies that if  $ \hfkhat (K,g) $ is supported in both Maslov parities, then so is $ \hfkhat(K,g-1) $. Together with the graded Euler characteristic formula, this observation yields the following criterion for fiberedness in terms of the Alexander polynomial and the parameters of a standard (1,1) diagram.

\begin{cor}\label{cor:n<+8}
	Suppose the standard (1,1) diagram $ \mfd (a,b,c,d)$ specifies a (1,1) knot  $K\subset S^3$ whose Alexander polynomial is
	$$ \Delta_K(t)=\sum_{i=-m}^{m}a_it^i, \quad a_m\neq0,\ m\geq2. $$
	If
	$$ 2a+b+c<\sum_{i=-m}^{m}|a_i|+8, $$
	then $K$ is fibered if and only if $\Delta_K(t)$ is monic.
\end{cor}

We next consider the third-to-top term of knot Floer homology. For knots of oriented $U$-torsion order one, Zhu \cite[Theorem 1.2]{Zhu26} proved that
$$ \dim_{\bbf_2} \hfkhat (K,g-2) \geq \dim_{\bbf_2} \hfkhat (K,g). $$
By adapting the geometric construction used in the proof of Theorem \ref{thm:main1}, we obtain the following lower bound for (1,1) knots.
\begin{thm}\label{thm:r_g-2}
	Let $K\subset S^3$ be a nontrivial (1,1) knot of genus $g$. Then
	$$ \rk\hfkhat (K,g-2) \geq \min\{\rk\hfkhat (K,g)-1,\,2\}. $$
\end{thm}
In particular, the third-to-top term of knot Floer homology is nontrivial for every nonfibered (1,1) knot.
For fibered knots, Cheng and Hedden \cite[Problem 4.6]{CH26} asked how the third-to-top term of knot Floer homology is related to the dynamics of the monodromy.
Recently, Truong \cite{Tru26} proved that this term is nontrivial whenever the monodromy is neither right-veering nor left-veering. Combining these two results, we obtain the following corollary.
\begin{cor}\label{cor:monodromy}
	Let $K\subset S^3$ be a nontrivial (1,1) knot of genus $g$. If
	$$ \hfkhat (K,g-2)=0, $$
	then $K$ is fibered and its monodromy is either right-veering or left-veering.
\end{cor}


The bounds in Theorems \ref{thm:main1} and \ref{thm:r_g-2} are sharp.
In Example \ref{eg:sharp}, we construct an infinite family of nonfibered (1,1) knots $ \{K_m\}_{m\geq 2} $ of genus 7 satisfying
$$ \begin{aligned}
	\rk\hfkhat (K_m,7) & =m, \\
	\rk\hfkhat (K_m,6) & =m+1, \\
	\rk\hfkhat (K_m,5) & =2.
\end{aligned}  $$
Thus, for every $m\geq 3$, the lower bounds for the next-to-top and third-to-top terms are attained simultaneously, even with the genus fixed.

In lower Alexander gradings, arbitrarily many consecutive terms may vanish.
In Example \ref{eg:r_g-3vanish}, we construct a nonfibered  (1,1) knot $ K_{2m-1,b} $ for $ m \geq 2, b \geq 3 $, of genus $ g=b(b+1)/2 $ satisfying
$$ \begin{aligned}
	\rk\hfkhat (K,g) &=m,\\
	\rk\hfkhat (K,g-1) &=2m-1,\\
	\rk\hfkhat (K,g-2) & =m-1, 
\end{aligned} $$
while
$$ \hfkhat (K,g-j) = 0,\quad 3\le j\le b. $$


\subsection*{Organization}
This paper is organized as follows.
In Section \ref{sec:prelimi}, we recall some background on (1,1) knots and their standard (1,1) diagrams.
In Section \ref{sec:proofmain}, we prove Theorem \ref{thm:main1} and Corollary \ref{cor:n<+8} by constructing and comparing injections between generators in the top two Alexander gradings.
In Section \ref{sec:r_g-2}, we extend the geometric construction to the third-to-top Alexander grading and prove Theorem \ref{thm:r_g-2}.
Finally, in Section \ref{sec:examples}, we present several families of examples illustrating the scope and sharpness of our results.

\subsection*{Declaration of AI use.}
The main ideas and the original proof of Theorem \ref{thm:main1} were developed by the author. Property (2) of Lemma \ref{lemma:Einjective1} was subsequently suggested by AI.
Theorem \ref{thm:r_g-2} and its proof in Section \ref{sec:r_g-2} arose from discussions between the author and AI. AI also contributed to the construction and computation of the examples. 
The author takes full responsibility for the content of this paper.

\subsection*{Acknowledgement}
The author is grateful to Cheng Chang for helpful discussions and for collaborating on the verification of the examples in this paper.

\section{Preliminaries}\label{sec:prelimi}

A properly embedded arc $ \gamma $ in a handlebody $ H $ is called \emph{trivial} if there exists an embedded disk $ D $ in $ H $ such that $ \gamma \subseteq \partial D $ and $ \partial D \cap \partial H = \partial D \setminus {\rm Int} \gamma $. A knot $ K $ in a three-manifold $ Y $ is called a \emph{(1,1) knot} if there exists a genus one Heegaard splitting $ Y = V_1 \cup V_2 $ such that $ K \cap V_i \ (i = 1, 2) $ is a properly embedded trivial arc.
Equivalently, $(1,1)$ knots are precisely those knots which admit genus one doubly pointed Heegaard diagrams $({T}^2,{\alpha},{\beta},z,w)$ (or \emph{$ (1,1) $ diagram} for brevity), see details in \cite{GMM05}.

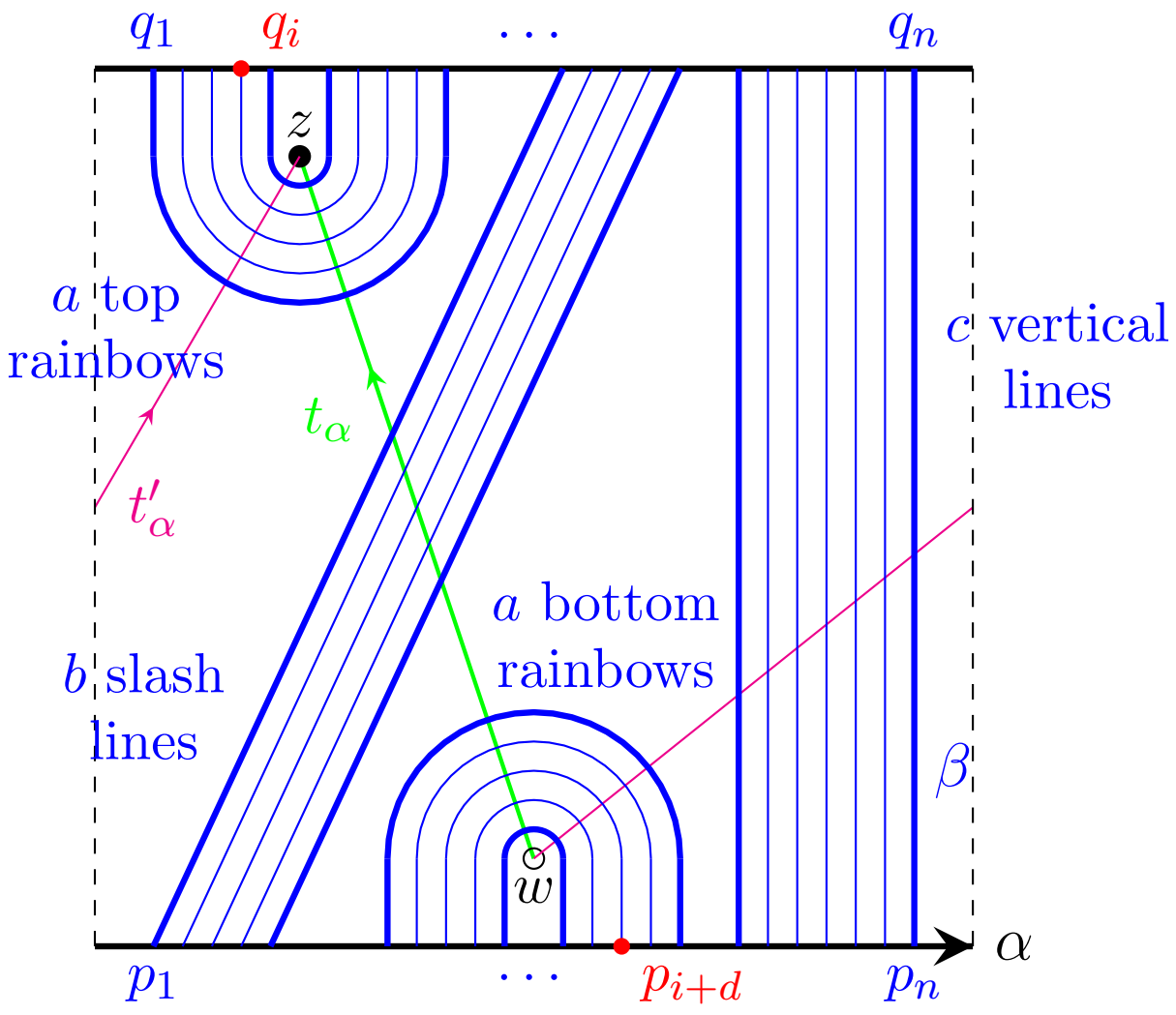
\begin{figure}[htbp]
	\centering
	\begin{tikzpicture}
		\def\y{2}
		\draw[very thick, decoration={markings, mark=at position 1 with {\arrow[scale=1.5]{>}}}, postaction={decorate}] (0,3*\y) -- (3*\y,3*\y)
		(0,0) -- (3*\y,0) node[right] {\large$ \alpha $};
		
		\draw[thick, green, decoration={markings, mark=at position 0.7 with \arrow{>}}, postaction={decorate}] (1.5*\y,0.3*\y) -- (0.7*\y,2.7*\y);
		\draw (1.5*\y,0.3*\y) circle(0.07) node[below] {$ w $};
		\draw[fill=black] (0.7*\y,2.7*\y) circle(0.07) node[above] {$ z $};
		\draw[green] (0.8*\y, 1.8*\y) node {$ t_{\alpha} $};
		
		\draw[magenta, decoration={markings, mark=at position 0.7 with \arrow{>}}, postaction={decorate}] (1.5*\y,0.3*\y) -- (3*\y,1.5*\y)
		(0,1.5*\y) -- (0.7*\y,2.7*\y);
		\draw[magenta] (0.2*\y, 1.5*\y) node {$ t'_{\alpha} $};
		
		\draw[very thick,blue](2.2*\y, 0) --  (2.2*\y, 3*\y)
		(2.8*\y, 0) --  (2.8*\y, 3*\y);
		\draw[thin,blue](2.3*\y, 0) --  (2.3*\y, 3*\y)
		(2.4*\y, 0) --  (2.4*\y, 3*\y)
		(2.5*\y, 0) --  (2.5*\y, 3*\y)
		(2.6*\y, 0) --  (2.6*\y, 3*\y)
		(2.7*\y, 0) --  (2.7*\y, 3*\y);
		\draw[blue] (2.8*\y, 0.6*\y) node[right] {\large$ \beta $};
		\draw[very thick, blue] (0.2*\y, 3*\y) -- (0.2*\y, 2.7*\y)
		(0.6*\y, 3*\y) -- (0.6*\y, 2.7*\y)
		(0.8*\y, 3*\y) -- (0.8*\y, 2.7*\y)
		(1.2*\y, 3*\y) -- (1.2*\y, 2.7*\y);
		\draw[thin, blue] (0.3*\y, 3*\y) -- (0.3*\y, 2.7*\y)
		(0.4*\y, 3*\y) -- (0.4*\y, 2.7*\y)
		(0.5*\y, 3*\y) -- (0.5*\y, 2.7*\y)
		(0.9*\y, 3*\y) -- (0.9*\y, 2.7*\y)
		(1.0*\y, 3*\y) -- (1.0*\y, 2.7*\y)
		(1.1*\y, 3*\y) -- (1.1*\y, 2.7*\y);
		\draw [very thick, blue,domain=-180:0] 
		plot ({0.7*\y + 0.5*\y*cos(\x)}, {2.7*\y + 0.5*\y*sin(\x)})
		plot ({0.7*\y + 0.1*\y*cos(\x)}, {2.7*\y + 0.1*\y*sin(\x)});
		\draw [thin, blue,domain=-180:0] 
		plot ({0.7*\y + 0.2*\y*cos(\x)}, {2.7*\y + 0.2*\y*sin(\x)})
		plot ({0.7*\y + 0.3*\y*cos(\x)}, {2.7*\y + 0.3*\y*sin(\x)})
		plot ({0.7*\y + 0.4*\y*cos(\x)}, {2.7*\y + 0.4*\y*sin(\x)});
		\draw[very thick, blue] (1.0*\y, 0) -- (1.0*\y, 0.3*\y)
		(1.4*\y, 0) -- (1.4*\y, 0.3*\y)
		(1.6*\y, 0) -- (1.6*\y, 0.3*\y)
		(2.0*\y, 0) -- (2.0*\y, 0.3*\y);
		\draw[thin, blue] (1.1*\y, 0) -- (1.1*\y, 0.3*\y)
		(1.2*\y, 0) -- (1.2*\y, 0.3*\y)
		(1.3*\y, 0) -- (1.3*\y, 0.3*\y)
		(1.7*\y, 0) -- (1.7*\y, 0.3*\y)
		(1.8*\y, 0) -- (1.8*\y, 0.3*\y)
		(1.9*\y, 0) -- (1.9*\y, 0.3*\y);
		\draw [very thick, blue,domain=180:0] 
		plot ({1.5*\y + 0.1*\y*cos(\x)}, {0.3*\y + 0.1*\y*sin(\x)})
		plot ({1.5*\y + 0.5*\y*cos(\x)}, {0.3*\y + 0.5*\y*sin(\x)});
		\draw [thin, blue,domain=180:0] 
		plot ({1.5*\y + 0.2*\y*cos(\x)}, {0.3*\y + 0.2*\y*sin(\x)})
		plot ({1.5*\y + 0.3*\y*cos(\x)}, {0.3*\y + 0.3*\y*sin(\x)})
		plot ({1.5*\y + 0.4*\y*cos(\x)}, {0.3*\y + 0.4*\y*sin(\x)});
		\draw[very thick,blue](0.2*\y, 0) --  (1.6*\y, 3*\y)
		(0.6*\y, 0) --  (2.0*\y, 3*\y);
		\draw[thin,blue] (0.3*\y, 0) --  (1.7*\y, 3*\y)
		(0.4*\y, 0) --  (1.8*\y, 3*\y)
		(0.5*\y, 0) --  (1.9*\y, 3*\y);
		
		\draw[dashed](0, 0) -- (0, 3*\y)
		(3*\y, 0) -- (3*\y, 3*\y);
		
		\draw[blue] (0.2*\y, 0) node[below] {$ p_1 $}
		(1.5*\y, 0) node[below] {$ \cdots $}
		(2.8*\y, 0) node[below] {$ p_n $}
		(0.2*\y, 3*\y) node[above] {$ q_1 $}
		(1.5*\y, 3*\y) node[above] {$ \cdots $}
		(2.8*\y, 3*\y) node[above] {$ q_n $};
		
		\draw[blue] (0.6*\y, 2.4*\y) node[below left] {$\begin{array}{c}a\text{ top}\\\text{rainbows}\end{array}$}
		(1.2*\y, 0.75*\y) node[above right] {$\begin{array}{c}a\text{ bottom}\\\text{rainbows}\end{array}$}
		(0.6*\y, 0.8*\y) node[left] {$\begin{array}{c}b\text{ slash}\\\text{lines}\end{array}$}
		(2.75*\y, 2*\y) node[right] {$\begin{array}{c}c\text{ vertical}\\\text{lines}\end{array}$};
		
		\draw[red, fill=red] (0.5*\y,3*\y) circle(0.05) node[above right] {$q_i$};
		\draw[red, fill=red] (1.8*\y,0*\y) circle(0.05) node[below right] {$p_{i+d}$};
	\end{tikzpicture}
	\caption{The standard (1,1) diagram $ \mfd(a,b,c,d)$. The points $q_i$ and $p_{i+d}$ marked in red are identified. The green arc $t_\alpha$ and the magenta arc $t'_\alpha$ represent two choices of an arc joining the basepoints $w$ and $z$.}
	\label{fig:HNF}
\end{figure}

Throughout this paper, let $K\subset S^3$ be a nontrivial (1,1) knot of Seifert genus $g$. Let $ (\bbt^2, \alpha, \beta, z, w) $ be a (1,1) diagram for $ K $. As described by Rasmussen in \cite{Ras05}, after isotopies, we can obtain another Heegaard diagram whose curves $ \alpha $ and $ \beta $ are in the positions illustrated in Figure \ref{fig:HNF}.
Cutting the torus along $\alpha$ yields an annulus in which $\beta$ decomposes into $a$ top rainbows, $a$ bottom rainbows, $b$ slash lines and $c$ vertical lines. Set
$$ s=2a+b,\quad n=2a+b+c. $$
Since $K$ is nontrivial, we have $s>0$. Label the endpoints on the bottom and top boundaries from left to right by $p_1,\ldots,p_n$ and $q_1,\ldots,q_n$, respectively. The twist parameter $d\in\{0,\ldots,n-1\}$ is determined by the identification $q_i\sim p_{i+d}$, where all subscripts are taken modulo $n$.
Following \cite{CY26}, we call such a (1,1) diagram \emph{standard} and denote it by $ \mfd (a,b,c,d) $, where $ a,b,c $ are nonnegative integers and $ 0\leq d < n $.

Observe that reflecting the annulus in Figure \ref{fig:HNF} from left to right interchanges the slash lines and the vertical lines, yielding a standard (1,1) diagram $ \mfd (a,c,b,d') $ of the mirror image $ K^* $ of $ K $, where
$ d'\equiv-2a-d\pmod n $. See \cite[Proposition 2.1]{CY26} for details.


\subsection{Orbit and height parameters}\label{subsec:newparameters}\hfill

\begin{figure}[htbp]
	\centering
	\begin{tikzpicture}
		\def\y{2.5}
		
		\draw (1.8*\y,0.3*\y) circle(0.07) node[below] {$ w $};
		\draw[fill=black] (0.6*\y,1.0*\y) circle(0.07) node[above] {$ z $};
		
		\draw[very thick,blue](2.4*\y, 0) --  (2.4*\y, 1.3*\y)
		(2.8*\y, 0) --  (2.8*\y, 1.3*\y);
		\draw[thin,blue](2.5*\y, 0) --  (2.5*\y, 1.3*\y)
		(2.6*\y, 0) --  (2.6*\y, 1.3*\y)
		(2.7*\y, 0) --  (2.7*\y, 1.3*\y);
		
		\draw[very thick, blue]
		(0.2*\y, 1.3*\y) -- (0.2*\y, 1.0*\y)
		(0.5*\y, 1.3*\y) -- (0.5*\y, 1.0*\y)
		(0.7*\y, 1.3*\y) -- (0.7*\y, 1.0*\y)
		(1.0*\y, 1.3*\y) -- (1.0*\y, 1.0*\y);
		\draw[thin, blue] 
		(0.3*\y, 1.3*\y) -- (0.3*\y, 1.0*\y)
		(0.4*\y, 1.3*\y) -- (0.4*\y, 1.0*\y)
		(0.8*\y, 1.3*\y) -- (0.8*\y, 1.0*\y)
		(0.9*\y, 1.3*\y) -- (0.9*\y, 1.0*\y);
		\draw [very thick, blue,domain=-180:0]
		plot ({0.6*\y + 0.4*\y*cos(\x)}, {1.0*\y + 0.4*\y*sin(\x)})
		plot ({0.6*\y + 0.1*\y*cos(\x)}, {1.0*\y + 0.1*\y*sin(\x)});
		\draw [thin, blue,domain=-180:0] 
		plot ({0.6*\y + 0.3*\y*cos(\x)}, {1.0*\y + 0.3*\y*sin(\x)})
		plot ({0.6*\y + 0.2*\y*cos(\x)}, {1.0*\y + 0.2*\y*sin(\x)});
		
		\draw[very thick, blue] 
		(1.4*\y, 0) -- (1.4*\y, 0.3*\y)
		(1.7*\y, 0) -- (1.7*\y, 0.3*\y)
		(1.9*\y, 0) -- (1.9*\y, 0.3*\y)
		(2.2*\y, 0) -- (2.2*\y, 0.3*\y);
		\draw[thin, blue] 
		(1.5*\y, 0) -- (1.5*\y, 0.3*\y)
		(1.6*\y, 0) -- (1.6*\y, 0.3*\y)
		(2.0*\y, 0) -- (2.0*\y, 0.3*\y)
		(2.1*\y, 0) -- (2.1*\y, 0.3*\y);
		\draw [very thick, blue, domain=180:0] 
		plot ({1.8*\y + 0.4*\y*cos(\x)}, {0.3*\y + 0.4*\y*sin(\x)})
		plot ({1.8*\y + 0.1*\y*cos(\x)}, {0.3*\y + 0.1*\y*sin(\x)});
		\draw [thin, blue, domain=180:0] 
		plot ({1.8*\y + 0.3*\y*cos(\x)}, {0.3*\y + 0.3*\y*sin(\x)})
		plot ({1.8*\y + 0.2*\y*cos(\x)}, {0.3*\y + 0.2*\y*sin(\x)});
		
		\draw[very thick,blue]
		(0.2*\y, 0) -- (1.8*\y, 1.3*\y)
		(0.6*\y, 0) -- (2.2*\y, 1.3*\y);
		\draw[thin,blue]
		(0.3*\y, 0) -- (1.9*\y, 1.3*\y)
		(0.4*\y, 0) -- (2.0*\y, 1.3*\y)
		(0.5*\y, 0) -- (2.1*\y, 1.3*\y);
		
		\foreach \x in {-0.6,-0.2,...,1.4} {
			\draw[thin, blue]
			(\x*\y, 1.7*\y) .. controls (\x*\y,2.0*\y) and (\x*\y+0.8*\y,2.7*\y) .. (\x*\y+0.8*\y, 3*\y);
		}
		\draw[very thick, blue]
		(1.0*\y, 1.7*\y) .. controls (1.0*\y,2.0*\y) and (1.8*\y,2.7*\y) .. (1.8*\y, 3*\y);
		\foreach \x in {1.4,1.8,...,3.0} {
			\draw[thin, blue]
			(\x*\y, 1.7*\y) .. controls (\x*\y,2.0*\y) and (\x*\y+0.8*\y,2.7*\y) .. (\x*\y+0.8*\y, 3*\y);
		}
		\draw[draw = none, fill = white]
		(3*\y,1.7*\y) -- (3*\y,3*\y) -- (3.6*\y,3*\y) -- (3.6*\y,1.7*\y)
		(-0.6*\y,1.7*\y) -- (-0.6*\y,3*\y) -- (0*\y,3*\y) -- (0*\y,1.7*\y);
		
		\draw[very thick, red, dashed, ->]
		(0.1*\y,0*\y) -- (0.1*\y,1.3*\y)
		(0.1*\y,1.7*\y) -- (0.1*\y,3.0*\y);
		
		\draw[very thick] (0,1.3*\y) -- (3*\y,1.3*\y)
		(0,0) -- (3*\y,0)
		(0,1.7*\y) -- (3*\y,1.7*\y)
		(0,3*\y) -- (3*\y,3*\y);
		
		\draw[blue] (0.2*\y, 0) node[below] {$ p_1 $}
		(1.5*\y, 0) node[below] {$ \cdots $}
		(2.8*\y, 0) node[below] {$ p_n $};
		
		\draw[blue] (0.2*\y, 1.3*\y) node[above] {$ q_1 $}
		(1.5*\y, 1.3*\y) node[above] {$ \cdots $}
		(2.8*\y, 1.3*\y) node[above] {$ q_n $};
		
		\draw[blue] (0.2*\y, 1.7*\y) node[below] {$ q_1 $}
		(1.5*\y, 1.7*\y) node[below] {$ \cdots $}
		(2.8*\y, 1.7*\y) node[below] {$ q_n $};
		
		\draw[blue] (0.2*\y, 3*\y) node[above] {$ p_1 $}
		(1.5*\y, 3*\y) node[above] {$ \cdots $}
		(2.8*\y, 3*\y) node[above] {$ p_n $};
		
		\draw[red, fill = red] 
		(1.0*\y, 1.7*\y) circle(0.05) node[below] {$q_i$}
		(1.8*\y, 3.0*\y) circle(0.05) node[above] {$p_{i+d}$};
		
		\draw (3.2*\y, 0.65*\y) node[right] {$D_v$};
		\draw (3.2*\y, 2.35*\y) node[right] {$D_t$};
		
		\draw[red]
		(0.1*\y, 0.65*\y) node[left] {$\gamma$}
		(0.1*\y, 2.35*\y) node[left] {$\gamma$};
		
	\end{tikzpicture}
	\caption{The decomposition of $D(a,b,c,d)$ into the subdiagrams $D_v$ and $D_t$. The highlighted arc in $D_t$ joins $q_i$ to $p_{i+d}$.}
	\label{fig:D_v and D_t}
\end{figure}
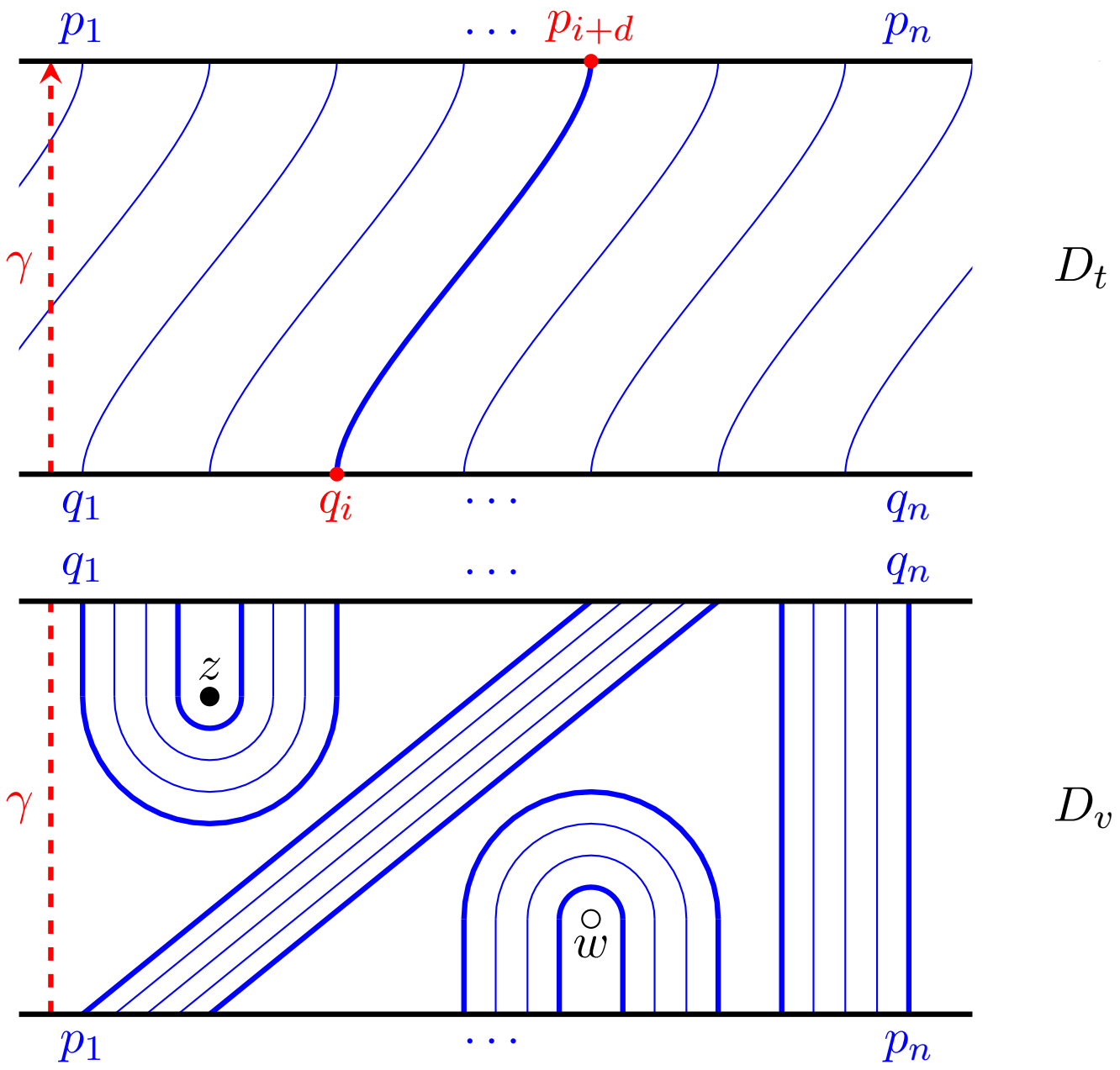

Chang and the author provide an alternative parametrization of standard (1,1) diagrams in \cite{CY26}.
As illustrated in Figure \ref{fig:D_v and D_t}, we decompose the standard diagram $ \mfd (a,b,c,d) $ into two subdiagrams $D_v$ and $D_t$. The subdiagram $D_v$ consists of the rainbows, slash lines and vertical lines, while $D_t$ consists of $n$ parallel arcs encoding the twist parameter $d$.

The bottom and top endpoints of $D_v$ are labeled by $p_1,\ldots,p_n$ and $q_1,\ldots,q_n$, respectively, from left to right. They are identified with the correspondingly labeled endpoints on the top and bottom boundaries of $D_t$, respectively. Each arc in $D_t$ connects $q_i$ to $p_{i+d}$, with subscripts taken modulo $n$. Let
$$ \begin{aligned}
	L&=\{p_i\,|\, 1\leq i\leq n\}, \quad &L'&=\{q_i\,|\, 1\leq i\leq n\},\\
	S&=\{p_i\,|\, 1\leq i\leq s\}, &S'&=\{q_i\,|\, 1\leq i\leq s\}.
\end{aligned} $$
Thus, $S$ and $S'$ consist of the bottom and top endpoints of the nonvertical arcs in $D_v$, respectively.
Let $T:L\to L$ be the permutation defined by $T(p_i)=p_{i+d}$, where the subscripts are taken modulo $n$.

\begin{mydef}
	For each $p_i\in S$, define its \emph{height} by
	$$ h(p_i)=\min\{k\geq1\,|\, T^{-k}(p_i)\in S\}, $$
	and its \emph{orbit} by
	$$ \mathcal{O}_\psi(p_i)=\{T^{-k}(p_i)\,|\, 0\leq k<h(p_i)\}. $$
	The induced bijection $\psi_s:S\to S'$ is given by
	$$ \psi_s(p_i)=q_{i-h(p_i)d}. $$
\end{mydef}

Geometrically, starting at $p_i$, we alternately follow arcs in $D_t$ and vertical lines in $D_v$ until reaching $S'$ for the first time. The resulting endpoint is $\psi_s(p_i)$.

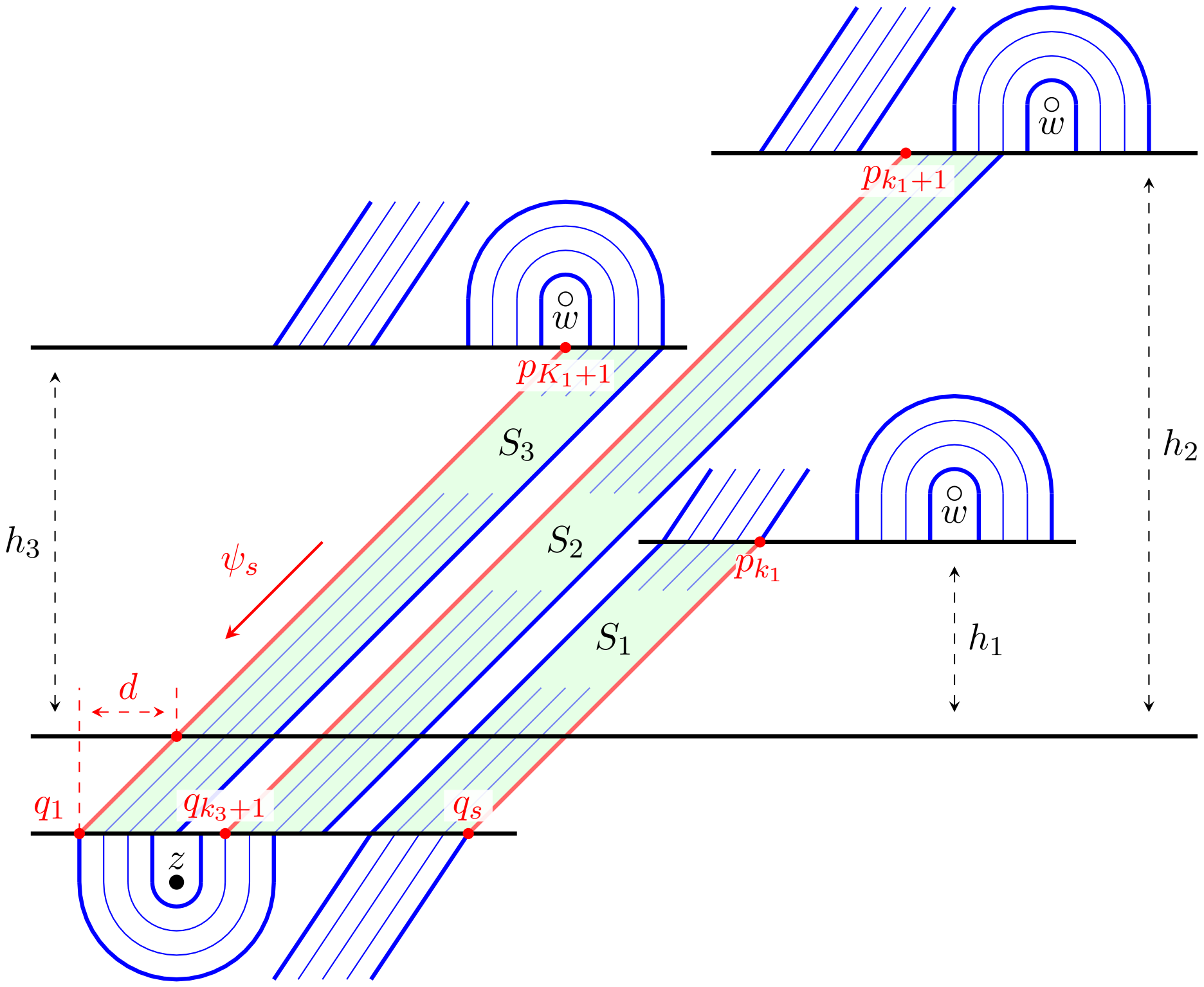
\begin{figure}[htbp]
	\centering
	\begin{tikzpicture}
		\def\y{2.5}
		
		\draw[draw = none, fill = green!10]
		(0.2*\y,0.6*\y) -- (2.2*\y,2.6*\y) -- (2.6*\y,2.6*\y) -- (0.6*\y,0.6*\y)
		(0.8*\y,0.6*\y) -- (3.6*\y,3.4*\y) -- (4.0*\y,3.4*\y) -- (1.2*\y,0.6*\y)
		(1.4*\y,0.6*\y) -- (2.6*\y,1.8*\y) -- (3.0*\y,1.8*\y) -- (1.8*\y,0.6*\y);
		
		\draw (3.8*\y,2.0*\y) circle(0.07) node[below] {$ w $};
		\draw (2.2*\y,2.8*\y) circle(0.07) node[below] {$ w $};
		\draw (4.2*\y,3.6*\y) circle(0.07) node[below] {$ w $};
		\draw[fill=black] (0.6*\y,0.4*\y) circle(0.07) node[above] {$ z $};
		
		\draw[thick, red, ->]
		(1.2*\y,1.8*\y) -- (\y,1.6*\y) node[above left]{$ \psi_s $} -- (0.8*\y,1.4*\y);
		\draw[very thick, red!60]
		(0.2*\y,0.6*\y) -- (2.2*\y,2.6*\y)
		(0.8*\y,0.6*\y) -- (3.6*\y,3.4*\y)
		(1.8*\y,0.6*\y) -- (3.0*\y,1.8*\y);
		\draw[very thick, blue] 
		(0.6*\y,0.6*\y) -- (2.6*\y,2.6*\y)
		(1.2*\y,0.6*\y) -- (4.0*\y,3.4*\y)
		(1.4*\y,0.6*\y) -- (2.6*\y,1.8*\y);
		\draw[thin, blue, opacity = 0.5]
		(0.3*\y,0.6*\y) -- (1.7*\y,2.0*\y)
		(0.4*\y,0.6*\y) -- (1.8*\y,2.0*\y)
		(0.5*\y,0.6*\y) -- (1.9*\y,2.0*\y)
		(0.9*\y,0.6*\y) -- (1.9*\y,1.6*\y)
		(1.0*\y,0.6*\y) -- (2.0*\y,1.6*\y)
		(1.1*\y,0.6*\y) -- (2.1*\y,1.6*\y)
		(1.5*\y,0.6*\y) -- (2.1*\y,1.2*\y)
		(1.6*\y,0.6*\y) -- (2.2*\y,1.2*\y)
		(1.7*\y,0.6*\y) -- (2.3*\y,1.2*\y)
		(2.1*\y,2.4*\y) -- (2.3*\y,2.6*\y)
		(2.2*\y,2.4*\y) -- (2.4*\y,2.6*\y)
		(2.3*\y,2.4*\y) -- (2.5*\y,2.6*\y)
		(2.3*\y,2.0*\y) -- (3.7*\y,3.4*\y)
		(2.4*\y,2.0*\y) -- (3.8*\y,3.4*\y)
		(2.5*\y,2.0*\y) -- (3.9*\y,3.4*\y)
		(2.5*\y,1.6*\y) -- (2.7*\y,1.8*\y)
		(2.6*\y,1.6*\y) -- (2.8*\y,1.8*\y)
		(2.7*\y,1.6*\y) -- (2.9*\y,1.8*\y);
		
		\draw[very thick, blue]
		(0.2*\y, 0.6*\y) -- (0.2*\y, 0.4*\y)
		(0.5*\y, 0.6*\y) -- (0.5*\y, 0.4*\y)
		(0.7*\y, 0.6*\y) -- (0.7*\y, 0.4*\y)
		(1.0*\y, 0.6*\y) -- (1.0*\y, 0.4*\y);
		\draw[thin, blue] 
		(0.3*\y, 0.6*\y) -- (0.3*\y, 0.4*\y)
		(0.4*\y, 0.6*\y) -- (0.4*\y, 0.4*\y)
		(0.8*\y, 0.6*\y) -- (0.8*\y, 0.4*\y)
		(0.9*\y, 0.6*\y) -- (0.9*\y, 0.4*\y);
		\draw [very thick, blue,domain=-180:0]
		plot ({0.6*\y + 0.4*\y*cos(\x)}, {0.4*\y + 0.4*\y*sin(\x)})
		plot ({0.6*\y + 0.1*\y*cos(\x)}, {0.4*\y + 0.1*\y*sin(\x)});
		\draw [thin, blue,domain=-180:0] 
		plot ({0.6*\y + 0.3*\y*cos(\x)}, {0.4*\y + 0.3*\y*sin(\x)})
		plot ({0.6*\y + 0.2*\y*cos(\x)}, {0.4*\y + 0.2*\y*sin(\x)});
		
		\draw[very thick, blue] 
		(3.4*\y, 1.8*\y) -- (3.4*\y, 2.0*\y)
		(3.7*\y, 1.8*\y) -- (3.7*\y, 2.0*\y)
		(3.9*\y, 1.8*\y) -- (3.9*\y, 2.0*\y)
		(4.2*\y, 1.8*\y) -- (4.2*\y, 2.0*\y)
		(1.8*\y, 2.6*\y) -- (1.8*\y, 2.8*\y)
		(2.1*\y, 2.6*\y) -- (2.1*\y, 2.8*\y)
		(2.3*\y, 2.6*\y) -- (2.3*\y, 2.8*\y)
		(2.6*\y, 2.6*\y) -- (2.6*\y, 2.8*\y)
		(3.8*\y, 3.4*\y) -- (3.8*\y, 3.6*\y)
		(4.1*\y, 3.4*\y) -- (4.1*\y, 3.6*\y)
		(4.3*\y, 3.4*\y) -- (4.3*\y, 3.6*\y)
		(4.6*\y, 3.4*\y) -- (4.6*\y, 3.6*\y);
		\draw[thin, blue] 
		(3.5*\y, 1.8*\y) -- (3.5*\y, 2.0*\y)
		(3.6*\y, 1.8*\y) -- (3.6*\y, 2.0*\y)
		(4.0*\y, 1.8*\y) -- (4.0*\y, 2.0*\y)
		(4.1*\y, 1.8*\y) -- (4.1*\y, 2.0*\y)
		(1.9*\y, 2.6*\y) -- (1.9*\y, 2.8*\y)
		(2.0*\y, 2.6*\y) -- (2.0*\y, 2.8*\y)
		(2.4*\y, 2.6*\y) -- (2.4*\y, 2.8*\y)
		(2.5*\y, 2.6*\y) -- (2.5*\y, 2.8*\y)
		(3.9*\y, 3.4*\y) -- (3.9*\y, 3.6*\y)
		(4.0*\y, 3.4*\y) -- (4.0*\y, 3.6*\y)
		(4.4*\y, 3.4*\y) -- (4.4*\y, 3.6*\y)
		(4.5*\y, 3.4*\y) -- (4.5*\y, 3.6*\y);
		\draw [very thick, blue, domain=180:0] 
		plot ({3.8*\y + 0.4*\y*cos(\x)}, {2.0*\y + 0.4*\y*sin(\x)})
		plot ({3.8*\y + 0.1*\y*cos(\x)}, {2.0*\y + 0.1*\y*sin(\x)})
		plot ({2.2*\y + 0.4*\y*cos(\x)}, {2.8*\y + 0.4*\y*sin(\x)})
		plot ({2.2*\y + 0.1*\y*cos(\x)}, {2.8*\y + 0.1*\y*sin(\x)})
		plot ({4.2*\y + 0.4*\y*cos(\x)}, {3.6*\y + 0.4*\y*sin(\x)})
		plot ({4.2*\y + 0.1*\y*cos(\x)}, {3.6*\y + 0.1*\y*sin(\x)});
		\draw [thin, blue, domain=180:0] 
		plot ({3.8*\y + 0.3*\y*cos(\x)}, {2.0*\y + 0.3*\y*sin(\x)})
		plot ({3.8*\y + 0.2*\y*cos(\x)}, {2.0*\y + 0.2*\y*sin(\x)})
		plot ({2.2*\y + 0.3*\y*cos(\x)}, {2.8*\y + 0.3*\y*sin(\x)})
		plot ({2.2*\y + 0.2*\y*cos(\x)}, {2.8*\y + 0.2*\y*sin(\x)})
		plot ({4.2*\y + 0.3*\y*cos(\x)}, {3.6*\y + 0.3*\y*sin(\x)})
		plot ({4.2*\y + 0.2*\y*cos(\x)}, {3.6*\y + 0.2*\y*sin(\x)});
		
		\draw[very thick,blue]
		(1.4*\y, 0) -- (1.8*\y, 0.6*\y)
		(1.0*\y, 0) -- (1.4*\y, 0.6*\y)
		(2.6*\y, 1.8*\y) -- (2.8*\y, 2.1*\y)
		(3.0*\y, 1.8*\y) -- (3.2*\y, 2.1*\y)
		(1.0*\y, 2.6*\y) -- (1.4*\y, 3.2*\y)
		(1.4*\y, 2.6*\y) -- (1.8*\y, 3.2*\y)
		(3.0*\y, 3.4*\y) -- (3.4*\y, 4.0*\y)
		(3.4*\y, 3.4*\y) -- (3.8*\y, 4.0*\y);
		\draw[thin,blue]
		(1.1*\y, 0) -- (1.5*\y, 0.6*\y)
		(1.2*\y, 0) -- (1.6*\y, 0.6*\y)
		(1.3*\y, 0) -- (1.7*\y, 0.6*\y)
		(2.7*\y, 1.8*\y) -- (2.9*\y, 2.1*\y)
		(2.8*\y, 1.8*\y) -- (3.0*\y, 2.1*\y)
		(2.9*\y, 1.8*\y) -- (3.1*\y, 2.1*\y)
		(1.1*\y, 2.6*\y) -- (1.5*\y, 3.2*\y)
		(1.2*\y, 2.6*\y) -- (1.6*\y, 3.2*\y)
		(1.3*\y, 2.6*\y) -- (1.7*\y, 3.2*\y)
		(3.1*\y, 3.4*\y) -- (3.5*\y, 4.0*\y)
		(3.2*\y, 3.4*\y) -- (3.6*\y, 4.0*\y)
		(3.3*\y, 3.4*\y) -- (3.7*\y, 4.0*\y);
		
		
		\draw[very thick] (0,0.6*\y) -- (2.0*\y,0.6*\y)
		(0.0*\y, 1.0*\y) -- (4.8*\y, 1.0*\y)
		(2.5*\y, 1.8*\y) -- (4.3*\y, 1.8*\y)
		(0.0*\y, 2.6*\y) -- (2.7*\y, 2.6*\y)
		(2.8*\y, 3.4*\y) -- (4.8*\y, 3.4*\y);
		
		\draw[dashed, red] (0.2*\y,0.6*\y) -- (0.2*\y,1.2*\y);
		\draw[dashed, red] (0.6*\y,1.2*\y) -- (0.6*\y,1.0*\y);
		\draw[dashed, red, <->] (0.25*\y,1.1*\y) -- (0.55*\y,1.1*\y);
		\draw[red] (0.4*\y, 1.1*\y) node[above] {$d$};
		\draw[draw = none, fill = white, opacity = 0.9]
		(0.6*\y,0.65*\y) rectangle (1.0*\y,0.78*\y)
		(1.7*\y,0.65*\y) rectangle (1.9*\y,0.78*\y)
		(2.0*\y,2.55*\y) rectangle (2.4*\y,2.42*\y)
		(3.4*\y,3.35*\y) rectangle (3.8*\y,3.22*\y)
		(2.9*\y,1.75*\y) rectangle (3.1*\y,1.62*\y);
		\draw[fill = red, red]
		(0.2*\y,0.6*\y) circle(0.05) node[above left] {$q_1$}
		(0.8*\y,0.6*\y) circle(0.05) node[above] {$q_{k_3+1}$}
		(1.8*\y,0.6*\y) circle(0.05) node[above] {$q_s$}
		(0.6*\y,1.0*\y) circle(0.05) 
		(2.2*\y,2.6*\y) circle(0.05) node[below] {$p_{K_1+1}$}
		(3.6*\y,3.4*\y) circle(0.05) node[below] {$p_{k_1+1}$}
		(3.0*\y,1.8*\y) circle(0.05) node[below] {$p_{k_1}$};
		
		\draw[dashed, <->] (0.1*\y,1.1*\y) -- (0.1*\y,2.5*\y);
		\draw[dashed, <->] (3.8*\y,1.1*\y) -- (3.8*\y,1.7*\y);
		\draw[dashed, <->] (4.6*\y,1.1*\y) -- (4.6*\y,3.3*\y);
		\draw
		(0.1*\y,1.8*\y) node[left] {$h_3$}
		(3.8*\y,1.4*\y) node[right] {$h_1$}
		(4.6*\y,2.2*\y) node[right] {$h_2$}
		(2.4*\y,1.4*\y) node {$S_1$}
		(2.2*\y,1.8*\y) node {$S_2$}
		(2.0*\y,2.2*\y) node {$S_3$};
		
	\end{tikzpicture}
	\caption{Orbit paths in the universal cover $ \bbr^2 $, illustrating the bunch and height parameters.}
\label{fig:parameters of diagram D}
\end{figure}

Since $\beta$ is connected and $s>0$, every $T$-orbit in $L$ meets $S$. Otherwise, the corresponding vertical lines and twist arcs would form a separate closed component of $\beta$. It follows that the orbits form a partition of $L$, that is,
$$ L=\bigsqcup_{i=1}^{s}\mathcal{O}_\psi(p_i), \quad \#\mathcal{O}_\psi(p_i)=h(p_i). $$
Tracing the paths from $p_i$ to $\psi_s(p_i)$ for all $p_i\in S$ yields the configuration in the universal cover illustrated in Figure \ref{fig:parameters of diagram D}. As shown in \cite{CY26}, these paths form at most three bunches of parallel paths, with all paths in each bunch having the same height. This observation leads to the following parameters.

\begin{mydef}\cite[Definition 3.8]{CY26}\label{def:newpara}
	Let $ \mfd(a,b,c,d) $ be a standard (1,1) diagram and $ S = \{p_i\,|\, 1\leq i\leq s\}$. 
	Write
	$$ \psi_s(p_1)=q_{1+K_3},\quad 0\leq K_3<s. $$
	If $ K_3>0 $, write
	$$ \psi_s(p_s)=q_{s-K_1},\qquad 0\leq K_1<s. $$
	If $ K_3=0 $, set $ K_1=s $. Define
	$$ k_1=s-K_3,\quad k_2=K_1+K_3-s,\quad k_3=s-K_1. $$
	Then there is a partition of $S=S_1\sqcup S_2\sqcup S_3 $, where
	$$ S_1=\{p_i:1\leq i\leq k_1\}, \quad S_2=\{p_i:k_1<i\leq k_1+k_2\}, \quad S_3=\{p_i:k_1+k_2<i\leq s\}. $$ 
	We call $ \vec k=(k_1,k_2,k_3) $ the \textit{bunch parameters} of $ \mfd (a,b,c,d) $.
	We define the \textit{height parameters} $\vec h=(h_1,h_2,h_3)$  of $ \mfd(a,b,c,d) $ as follows:
	If $ S_i\neq\varnothing$, set $ h_i=h(p_j) $ for any $ p_j\in S_i $; if $ S_2=\varnothing $ and $ S_3\neq\varnothing $, set $ h_2=h_1+h_3$; if $ S_2=S_3=\varnothing $, set $ h_2=h_3=0$. 
\end{mydef}
We call $ \mfd (a,b,c,d) $ \emph{isotropic} if $\psi_s(p_1)=q_{1} $ (or equivalently, $\psi_s(p_i)=q_{i}, \ 1 \leq i \leq s $). In this case, $ S_2=S_3 =\varnothing$, and $\vec{k} = (2a+b, 0 ,0),\ \vec{h} = (h_1, 0, 0) $.
If all of $ S_1, S_2, S_3 $ are nonempty, we in fact have $ h_2 = h_1 + h_3 $ \cite[Lemma 3.11]{CY26}. It is convenient to use the reduced version.

\begin{notation}\cite[Notation 3.14]{CY26}\label{note:reduced parameters}
	Let $ \mfd(a,b,c,d) $ be a standard (1,1) diagram.
	Define the \textit{reduced height parameters} $ \vec{H} $ and the \textit{reduced bunch parameters} $ \vec{K} $ of $ \mfd(a,b,c,d) $ by
	$$\vec{H}=(h_1,h_3), \quad \vec{K}=(K_1,K_3) = (k_1+k_2, k_2+k_3).$$
\end{notation}

The reduced bunch parameters $\vec K$ determine the bijection $\psi_s$ explicitly. Specifically, write
$$ S=S_1\sqcup S_2\sqcup S_3,\qquad S'=S'_3\sqcup S'_2\sqcup S'_1, $$
where
$$ \begin{aligned}
	S_1&=\{p_i:1\leq i\leq k_1\}, \qquad &S'_1&=\{q_i:K_3<i\leq s\},\\
	S_2&=\{p_i:k_1<i\leq K_1\}, &S'_2&=\{q_i:k_3<i\leq K_3\},\\
	S_3&=\{p_i:K_1<i\leq s\}, &S'_3&=\{q_i:1\leq i\leq k_3\}.
\end{aligned} $$
\begin{prop}\cite[Proposition 3.7]{CY26}\label{prop:psi}
	The bijection $\psi_s:S\to S'$ is given by
	$$ \psi_s(p_i)= \begin{cases}
		q_{i+K_3},&p_i\in S_1,\\
		q_{i-K_1+K_3},&p_i\in S_2,\\
		q_{i-K_1},&p_i\in S_3.
	\end{cases} $$
	For each $k=1,2,3$, the restriction of $\psi_s$ to $S_k$ is an order-preserving bijection onto $S'_k$, and $h(p_i)=h_k$ for every $p_i\in S_k$. 
\end{prop}

Observe that the index sets of $S_k$ and $S'_k$ are related by the reflection $j\mapsto s+1-j$. More precisely, for each $k\in\{1,2,3\}$,
\begin{equation}\label{eq：symSS'}
	q_j\in S'_k\quad\Leftrightarrow\quad p_{s+1-j}\in S_k.
\end{equation}

By Definition \ref{def:newpara} and the orbit decomposition of $L$, we have
$$ k_1+k_2+k_3=s,\quad \vec k\cdot\vec h = \vec K \cdot\vec H =n. $$
Conversely, given a standard diagram $\mfd (a,b,c,d) $, the reduced parameters $ \vec{H} $ and $ \vec{K} $ can be computed from the triple $ (n, d, s) $ \cite[Theorem 4.8]{CY26}. Consequently, we have
\begin{thm}\cite[Corollary 4.12]{CY26}
	For a non-isotropic standard (1, 1) diagram, the quadruple $ (a, b, c, d) $ and the data $(a,b,\vec H,\vec K)$ determine one another uniquely.
\end{thm}
In the isotropic case, the data $(a,b,\vec H,\vec K)$ need not determine a unique standard diagram. However, there are only finitely many such diagrams, each representing a knot in $L(p,q)$ for a fixed $p=h_1$ and a distinct value of $q$. 
For knots in $S^3$, we have $p=1$ and $q=0$, so the diagram is uniquely determined. Thus, the quadruple $(a,b,\vec H,\vec K)$ gives an alternative parametrization of standard (1,1) diagrams of knots in $ S^3 $. 
We also write $ \mfd (a,b,\vec H,\vec K) $ for $ D(a,b,c,d) $.

\subsection{(2,1)-presentations and knot Floer homology}\label{subsec:2,1pre} \hfill

A $(2,1)$-presentation is a group presentation of the form $\langle X,Y\,|\, R(X,Y)\rangle$ with two generators and one relator. For any word $W$ in the free group $F(X,Y)$, we write $\overline W=W^{-1}$.

Following \cite{HWY24}, we recall how to obtain a $(2,1)$-presentation of $\pi_1(S^3\setminus K)$ directly from a (1,1) diagram $ \mathcal{H} $. 
Orient $\alpha$ from left to right as in Figure \ref{fig:HNF}, and orient $\beta$ so that $\alpha\cdot\beta=1$. Choose the oriented arc $t_\alpha$ from $w$ to $z$ as shown in Figure \ref{fig:HNF}.
Traverse $\beta$ once in its oriented direction and record its intersections with $\alpha$ and $t_\alpha$. At each intersection with $\alpha$, write $X$ or $\Xm$ according to whether the local intersection sign of $\alpha$ with $\beta$ is positive or negative. Similarly, at each intersection with $t_\alpha$, write $Y$ or $\Ym$ according to the corresponding local intersection sign. Let $R(X,Y)$ be the resulting cyclic word. Then
\begin{equation}\label{eq:geopre}
	\pi_1(S^3 \setminus K) \cong \langle X,Y \,|\, R(X,Y) \rangle.
\end{equation}
This presentation arises from a genus-two Heegaard splitting of the knot exterior. We call it the \emph{geometric presentation} associated with a (1,1) diagram $ \mathcal{H} $ and denote it by $\pi_{\mathcal{H}} $.

For the geometric presentation associated with a standard diagram $ \mfd $, the subwords corresponding to bottom rainbows, top rainbows, slash lines and vertical lines are
\begin{equation}\label{eq:4arcs}
	X Y \Xm,\quad \Xm Y X,\quad X \Ym X,\quad X^2,
\end{equation}
respectively, or their inverses, depending on the direction of traversal. 
Up to cyclic permutation, we may write
$$ R(X,Y)=X^{\nu_1}Y^{\epsilon_1} X^{\nu_2}Y^{\epsilon_2}\cdots X^{\nu_s}Y^{\epsilon_s}, $$
where $\nu_i\neq0 $ and $\epsilon_i\in\{\pm1\}$ for $1\leq i\leq s$. Moreover,
$$ \sum_{i=1}^{s}\nu_i=1,\quad \sum_{i=1}^{s}|\nu_i|=n. $$
We define
\begin{equation}\label{eq:E}
	E=\sum_{i=1}^{s}\epsilon_i.
\end{equation}
Geometrically, $ E $ is the algebraic intersection number $ t_\alpha\cdot\beta $.

An $X$-letter is an occurrence of either $X$ or $\Xm$ in $R(X,Y)$. Label the $X$-letters in cyclic order and denote by $x_i$ the intersection point corresponding to the $i$-th $X$-letter. Thus, $x_1,\ldots,x_n$ and $p_1,\ldots,p_n$ are two labelings of $\alpha\cap\beta$, according to the cyclic orders along $\beta$ and $\alpha$, respectively.

For each $x\in\alpha\cap\beta$, let $\delta(x)\in\{\pm1\}$ denote the local intersection sign of $\alpha$ with $\beta$ at $x$. Each $X$-block $X^{\nu_i}$ corresponds to an orbit $ \mathcal{O}_\psi(p_j)$ with
$$ h(p_j)=|\nu_i|,\quad \delta(x)={\sgn}(\nu_i) \text{ for all } x \in \mathcal{O}_\psi(p_j). $$
In particular, $\delta$ is constant on each orbit.

Hedden, Wang and Yang \cite{HWY24} showed that the knot Floer homology of a $(1,1)$ knot can be computed directly from the relator $R(X,Y)$ of a geometric presentation.
We briefly recall some facts underlying this computation.

For a standard (1,1) diagram $ \mfd $ of $ K $, the chain complex $ \widehat{CFK}(K) $ is generated by the intersection points of $\alpha$ and $\beta$. Note that $ \mfd $ is reduced, every bigon contains at least one basepoint. Hence the differential vanishes. Thus, computing $ \hfkhat(K) $ amounts to determining the Alexander and Maslov gradings of the intersection points corresponding to the $X$-letters in $R(X,Y)$. In particular, $ \hfkhat(K) $ is a free abelian group, and its bigraded ranks are independent of the choice of coefficients.

Let $F$ and $M$ denote the Alexander and Maslov gradings, respectively. For any $x,y\in\alpha\cap\beta$ and $\phi\in\pi_2(x,y)$, we have
$$ F(x)-F(y) =n_z(\phi)-n_w(\phi),\quad M(x)-M(y) =\mu(\phi)-2n_w(\phi), $$
where $\mu(\phi)$ is the Maslov index of $\phi$, and $n_z(\phi)$ and $n_w(\phi)$ are its multiplicities at $z$ and $w$, respectively. 
Moreover, the local intersection signs determine the relative Maslov grading modulo two, that is, $ (-1)^{M(x)-M(y)}=\delta(x)\delta(y) $.

Since the differential vanishes, we have
$$ \rk\widehat{HFK}(K)=\#(\alpha\cap\beta)=2a+b+c. $$
Furthermore, the graded Euler characteristic formula gives
$$ \Delta_K(t)=\sum_{x\in\alpha\cap\beta}(-1)^{M(x)}t^{F(x)}. $$
To compare the ranks in the top Alexander gradings, it suffices to determine the Alexander gradings of the intersection points up to an overall shift. Since $\beta$ is connected, this can be achieved by computing the grading differences between consecutive intersection points along $\beta$, as described in the following lemma.

\begin{lemma}\label{lemma:differon4arcs}
	Suppose that $W_i$ is one of the four subwords listed in \eqref{eq:4arcs}, with its two $X$-letters corresponding to $x_i$ and $x_{i+1}$, respectively. Then
	$$ F(x_i)-F(x_{i+1})=
	\begin{cases}
		1, &W_i=\Xm YX,\\
		1,&W_i=X Y \Xm,\\
		-E-1,&W_i=X \Ym X,\\
		-E,&W_i=X^2.
	\end{cases} $$
	For the inverse of each of the above subwords, the corresponding grading difference has the opposite sign.
\end{lemma}
\begin{proof}
	Following the proof of \cite[Proposition 6.2]{HWY24}, let $Z=Y^EX$ and let $R'(Z,Y)$ be the reduced relator of $R(Y^{-E}Z,Y)$. Consider the resulting presentation
	$$ \langle Y,Z\,|\, R'(Z,Y)\rangle, $$
	with the abelianization given by $Y\mapsto1$ and $Z\mapsto0$. Label the $Z$-letters in $R'(Z,Y)$ in sequence so that the $i$-th $Z$-letter corresponds to the $i$-th $X$-letter in $R(X,Y)$. By \cite[Equation (15)]{HWY24} and the definition of the grading on the $Z$-letters, if the two $Z$-letters corresponding to $x_i$ and $x_{i+1}$ are separated by $Y^k$, then
	$$ F(x_i)-F(x_{i+1})=k. $$
	Substituting $X=Y^{-E}Z$, we obtain
	$$ \begin{aligned}
		\Xm YX & = \Zm YZ,\\
		XY \Xm & = Y^{-E} Z Y \Zm Y^E,\\
		X \Ym X & = Y^{-E}ZY^{-E-1}Z,\\
		X^2 & = Y^{-E}ZY^{-E}Z.
	\end{aligned} $$
	Since consecutive $Z$-letters of opposite signs are separated by $Y$ or $\Ym$, no $Z$-letters are cancelled in the reduction. The exponents of $Y$ between the two $Z$-letters are $1$, $1$, $-E-1$ and $-E$, respectively. Taking the inverse of a subword negates the corresponding exponent. The conclusion follows.
\end{proof}	

We now express Lemma \ref{lemma:differon4arcs} in terms of the intersection points in the standard diagram $\mfd$. Note that the subwords $ X^2,\ X\Ym X,\ XY\Xm,\ \Xm YX $ and their inverses correspond to the vertical lines, slash lines, bottom rainbows and top rainbows, respectively. Since $q_i$ is identified with $p_{i+d}$ under the gluing, we have $F(q_i)=F(p_{i+d})$. For convenience, we retain both labels to distinguish the two preimages of the same intersection point in the cut annulus. Thus Lemma \ref{lemma:differon4arcs} gives
\begin{equation}\label{eq:arcgrading}
	\begin{aligned}
		F(p_{s+b+1-i})-F(p_i) & = 1, & & b<i\leq a+b,\\
		F(q_{2a+1-j})-F(q_j) & = 1,  & & 1\leq j\leq a, \\
		F(p_i)-F(q_i) & = -E, & & s<i\leq n,\\
		F(p_i)-F(q_{i+2a}) & = -E-1, & &1\leq i\leq b.
	\end{aligned}
\end{equation}
Although the relative Maslov gradings are generally less apparent from the diagram, 
each rainbow bounds a bigon $\phi$ satisfying
$$ \mu(\phi)=n_z(\phi)+n_w(\phi)=1. $$
Hence the relative Maslov and Alexander gradings of its endpoints agree. In particular, the Maslov grading increases by one from the left endpoint to the right endpoint of each rainbow.

\section{Proof of Theorem \ref{thm:main1}}\label{sec:proofmain}

Let $ K $ be a nontrivial (1,1) knot in $ S^3 $ of Seifert genus $g$, and let $ \mfd (a,b,c,d) $ be a standard (1,1)  diagram of $K$. Throughout the remainder of this paper, we write
$$ r_j := \rk\hfkhat (K,j), \quad r_{j,m} := \rk\hfkhat_m (K,j) $$
for each $j, m\in\bbz$. By the symmetry of knot Floer homology, we have $r_j=r_{-j}$. Moreover, since the differential vanishes,
$$ r_j=\#\{x\in\alpha\cap\beta\,|\, F(x)=j\}, \quad r_{j, m}=\#\{x\in\alpha\cap\beta\,|\, F(x)=j, \ M(x) = m \}. $$

By Equation \eqref{eq:arcgrading}, the Alexander grading increases by one from the left endpoint to the right endpoint of each rainbow, independently of $E$. Moreover, the Alexander grading is preserved along vertical lines when $E=0$ and along slash lines when $E=-1$.
In particular, when $E=0$, the Alexander grading is constant on each orbit $\mathcal{O}_\psi(p_i)$. Consequently,
$$ r_j=\sum_{\substack{p_i\in S, \ F(p_i)=j}}h(p_i), \quad j \in \bbz. $$
This allows us to compare the ranks of knot Floer homology in the top two Alexander gradings using the height parameters. We therefore divide the proof into two cases according to whether $ E\in\{0,-1\} $.

\subsection{The case $E\in \{0, -1\}$}\label{subsec:E0}\hfill

We first consider the case $E=0$. 
Let
$$ \mathcal{T}=\{p_i\in S\,|\, F(p_i)=g\}, \quad \mathcal{N}=\{p_i\in S\,|\, F(p_i)=g-1\}. $$
We then have
$$ r_g=\sum_{p_i\in\mathcal{T}} h(p_i), \quad r_{g-1}=\sum_{p_i\in\mathcal{N}} h(p_i). $$
Since the height function $h$ is constant on each $S_k$, we first investigate the distribution of $\mathcal{T}$ among $S_1,S_2$ and $S_3$.

\begin{lemma}\label{lemma:E0location}
	Suppose that $E=0$. Then $\mathcal{T}$ is contained in exactly one of $S_1,\ S_2,\ S_3$. Moreover, if $\mathcal{T} \subseteq S_k$, $ k = 1,2,3 $, then
	$$ p_{a+b},p_{a+b+1} \in S_k. $$
\end{lemma}

\begin{proof}
	Let $p_i\in\mathcal{T}$ and write $\psi_s(p_i)=q_j$. Since $E=0$, we have $ F(p_i)=F(q_j)=g $. 
	By Equation \eqref{eq:arcgrading}, the Alexander grading increases by one from the bottom endpoint to the top endpoint of each slash line and from the left endpoint to the right endpoint of each rainbow. Since $g$ is the maximal Alexander grading, neither $p_i$ nor $q_j$ can be the left endpoint of a rainbow, and $p_i$ cannot be the bottom endpoint of a slash line. Hence
	\begin{equation}\label{eq:topgrading1}
		a+b<i\leq s,\qquad a<j\leq s.
	\end{equation}
	Suppose that $p_i\in S_k$, $ k = 1, 2, 3$. By Proposition \ref{prop:psi}, we have $q_j\in S'_k$ and hence $p_{s+1-j}\in S_k$.
	Since
	$$ s+1-j\leq a+b<a+b+1\leq i $$
	and $S_k$ consists of consecutive points, we obtain
	$$ p_{a+b},\ p_{a+b+1}\in S_k. $$
	Thus, every $S_k$ meeting $\mathcal{T}$ contains both $p_{a+b}$ and $p_{a+b+1}$. Since $S_1,S_2,S_3$ are pairwise disjoint, $\mathcal{T}$ is contained in exactly one of them.	
\end{proof}


By Lemma \ref{lemma:E0location}, all orbits in the top Alexander grading belong to the same bunch. Using the symmetry of the index sets of $S_k$ and $S'_k$, we construct a height-preserving injection by tracing either the top or the bottom rainbows.

\begin{lemma}\label{lemma:E0injective}
	Suppose that $E=0$ and $\mathcal{T}\subseteq S_k$, $ k = 1,2,3$. Then there exists an injection
	$$ f:\mathcal{T} \to \mathcal{N}\cap S_k $$
	such that, for each $ p_i\in\mathcal{T} $, $ h(f(p_i)) = h(p_i) $ and
	$$ M(T^{-u}(p_i)) - M(T^{-u}(f(p_i))) = 1, \quad 0 \leq u < h(p_i). $$
\end{lemma}

\begin{proof}
	By Lemma \ref{lemma:E0location}, $S_k$ contains both $p_{a+b}$ and $p_{a+b+1}$. Let $l$ and $r$ denote the numbers of points in $S_k$ to the left and right of the center of the bottom rainbows, respectively. Thus,
	$$ S_k=\{p_{a+b-l+1},\cdots, p_{a+b}, p_{a+b+1}, \cdots, p_{a+b+r}\}, $$
	where $l,r\geq1$. By Proposition \ref{prop:psi}, the corresponding set $S'_k$ is given by
	$$ S'_k=\{q_{a-r+1},\ldots,q_{a+l}\}. $$
	Let $p_i\in\mathcal{T}$ and write $\psi_s(p_i)=q_j$. By \eqref{eq:topgrading1},
	$$ a+b<i\leq a+b+r,\quad a<j\leq a+l. $$
	In particular, $p_i$ always lies to the right of the center of the bottom rainbows, while $q_j$ lies to the right of the center of the top rainbows. We distinguish two cases.
	\begin{enumerate}
		\item Suppose that $ l \geq r $.
		Write $i=a+b+t$, where $1\leq t\leq r$.
		Tracing the bottom rainbow from $p_i$, we reach its other endpoint $p_{a+b+1-t}$, which also lies in $S_k$ since $t\leq r\leq l$. We therefore define
		$$ f(p_i)=p_{a+b+1-t}. $$
		As illustrated on the left side of in Figure \ref{fig:f}.
		
		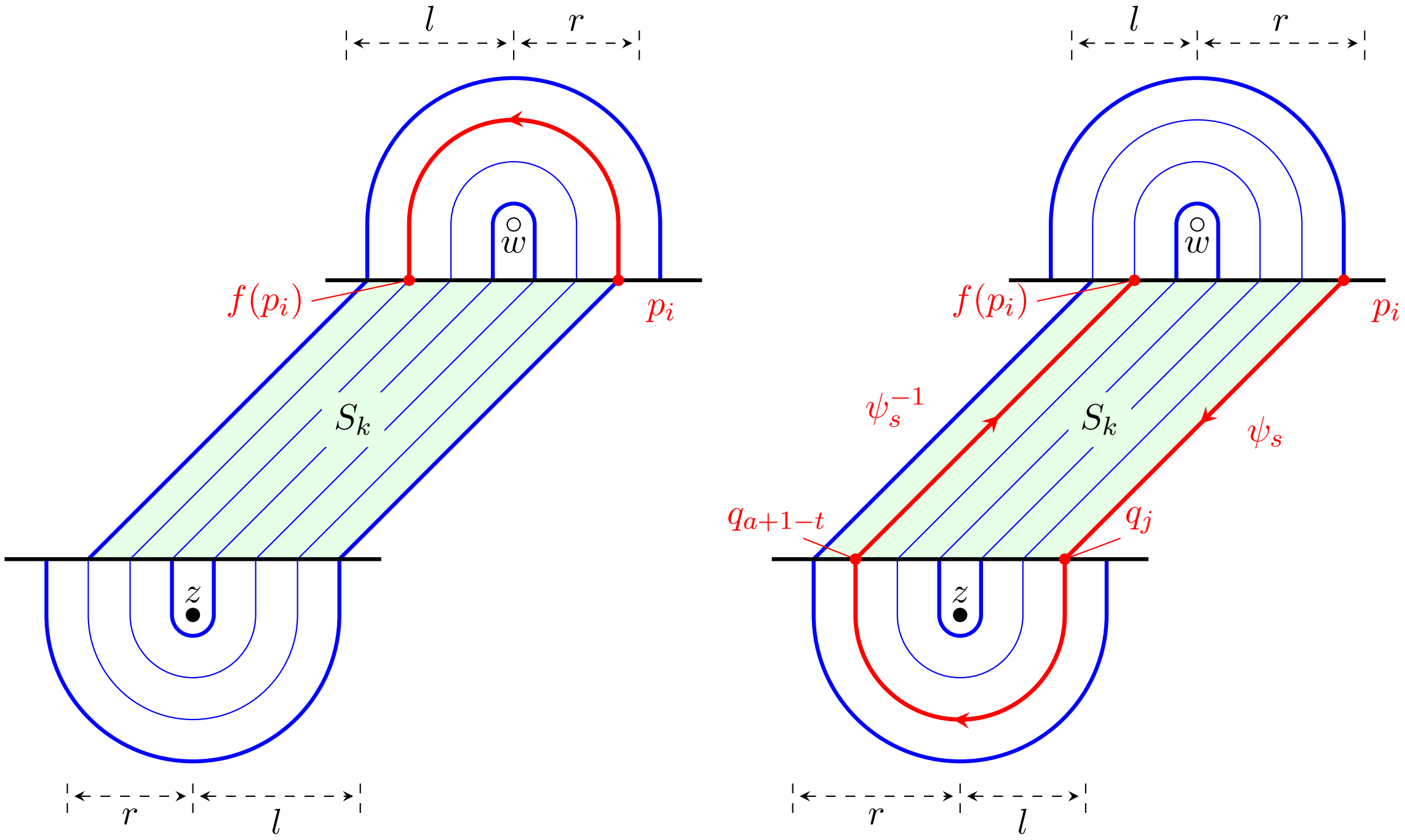
\begin{figure}[htbp]
		\centering
		\begin{tikzpicture}
			\def\y{1.5}
			\begin{scope}
				
				\draw[draw=none, fill=green!10]
				(0.6*\y,0) -- (2.6*\y,2*\y) -- (4.4*\y,2*\y)
				-- (2.4*\y,0) -- cycle;
				
				\draw (3.65*\y,2.4*\y) circle (0.07) node[below] {$w$};
				\draw[fill=black] (1.35*\y,-0.4*\y) circle (0.07) node[above] {$z$};
				
				\draw[very thick, blue]
				(0.6*\y,0) -- (2.6*\y,2*\y)
				(2.4*\y,0) -- (4.4*\y,2*\y);
				\draw[blue]
				(0.9*\y,0) -- (2.9*\y,2*\y)
				(1.2*\y,0) -- (3.2*\y,2*\y)
				(1.5*\y,0) -- (3.5*\y,2*\y)
				(1.8*\y,0) -- (3.8*\y,2*\y)
				(2.1*\y,0) -- (4.1*\y,2*\y);
				\node[fill=green!10] at (2.5*\y,\y) {$S_k$};
				
				\draw[very thick, blue]
				(2.6*\y,2*\y) -- (2.6*\y,2.4*\y) arc (180:0:1.05*\y) -- (4.7*\y,2*\y)
				(3.5*\y,2*\y) -- (3.5*\y,2.4*\y) arc (180:0:0.15*\y) -- (3.8*\y,2*\y);
				\draw[blue]
				(3.2*\y,2*\y) -- (3.2*\y,2.4*\y) arc (180:0:0.45*\y) -- (4.1*\y,2*\y);
				
				\draw[very thick, blue]
				(0.3*\y,0) -- (0.3*\y,-0.4*\y) arc (180:360:1.05*\y) -- (2.4*\y,0)
				(1.2*\y,0) -- (1.2*\y,-0.4*\y) arc (180:360:0.15*\y) -- (1.5*\y,0);
				\draw[blue]
				(0.6*\y,0) -- (0.6*\y,-0.4*\y) arc (180:360:0.75*\y) -- (2.1*\y,0)
				(0.9*\y,0) -- (0.9*\y,-0.4*\y) arc (180:360:0.45*\y) -- (1.8*\y,0);
				
				\draw[red, line width=1.3pt]
				(4.4*\y,2*\y) -- (4.4*\y,2.4*\y)
				arc (0:180:0.75*\y) -- (2.9*\y,2*\y);
				\draw[very thick, red, ->] (3.65*\y,2.4*\y) ++(78:0.75*\y) arc (78:94:0.75*\y);
				
				\draw[very thick]
				(0,0) -- (2.7*\y,0)
				(2.3*\y,2*\y) -- (5*\y,2*\y);
				
				\draw[red,fill=red] (2.9*\y,2*\y) circle (0.055);
				\draw[red,fill=red] (4.4*\y,2*\y) circle (0.055);
				\draw[thin,red] (2.9*\y,2*\y) -- (2.2*\y,1.85*\y)
				node[left,inner sep=2pt] {$f(p_i)$};
				\node[red] at (4.71*\y,1.78*\y) {$p_i$};
				
				\draw[dashed]
				(2.45*\y,3.58*\y) -- (2.45*\y,3.82*\y)
				(3.65*\y,3.58*\y) -- (3.65*\y,3.82*\y)
				(4.55*\y,3.58*\y) -- (4.55*\y,3.82*\y)
				(0.45*\y,-1.82*\y) -- (0.45*\y,-1.58*\y)
				(1.35*\y,-1.82*\y) -- (1.35*\y,-1.58*\y)
				(2.55*\y,-1.82*\y) -- (2.55*\y,-1.58*\y);
				\draw[dashed,<->] (2.5*\y,3.7*\y) -- (3.6*\y,3.7*\y) node[midway,above] {$l$};
				\draw[dashed,<->] (3.7*\y,3.7*\y) -- (4.5*\y,3.7*\y) node[midway,above] {$r$};
				\draw[dashed,<->] (0.5*\y,-1.7*\y) -- (1.3*\y,-1.7*\y) node[midway,below] {$r$};
				\draw[dashed,<->] (1.4*\y,-1.7*\y) -- (2.5*\y,-1.7*\y) node[midway,below] {$l$};
			\end{scope}
			
			\begin{scope}[shift={(5.2*\y,0)}]
				
				\draw[draw=none, fill=green!10]
				(0.6*\y,0) -- (2.6*\y,2*\y) -- (4.4*\y,2*\y)
				-- (2.4*\y,0) -- cycle;
				
				\draw (3.35*\y,2.4*\y) circle (0.07) node[below] {$w$};
				\draw[fill=black] (1.65*\y,-0.4*\y) circle (0.07) node[above] {$z$};
				
				\draw[very thick, blue]
				(0.6*\y,0) -- (2.6*\y,2*\y);
				\draw[blue]
				(1.2*\y,0) -- (3.2*\y,2*\y)
				(1.5*\y,0) -- (3.5*\y,2*\y)
				(1.8*\y,0) -- (3.8*\y,2*\y)
				(2.1*\y,0) -- (4.1*\y,2*\y);
				\node[fill=green!10] at (2.65*\y,\y) {$S_k$};
				
				\draw[very thick, blue]
				(2.3*\y,2*\y) -- (2.3*\y,2.4*\y) arc (180:0:1.05*\y) -- (4.4*\y,2*\y)
				(3.2*\y,2*\y) -- (3.2*\y,2.4*\y) arc (180:0:0.15*\y) -- (3.5*\y,2*\y);
				\draw[blue]
				(2.6*\y,2*\y) -- (2.6*\y,2.4*\y) arc (180:0:0.75*\y) -- (4.1*\y,2*\y)
				(2.9*\y,2*\y) -- (2.9*\y,2.4*\y) arc (180:0:0.45*\y) -- (3.8*\y,2*\y);
				
				\draw[very thick, blue]
				(0.6*\y,0) -- (0.6*\y,-0.4*\y) arc (180:360:1.05*\y) -- (2.7*\y,0)
				(1.5*\y,0) -- (1.5*\y,-0.4*\y) arc (180:360:0.15*\y) -- (1.8*\y,0);
				\draw[blue]
				(1.2*\y,0) -- (1.2*\y,-0.4*\y) arc (180:360:0.45*\y) -- (2.1*\y,0);
				
				\draw[red, line width=1.3pt]
				(4.4*\y,2*\y) -- (2.4*\y,0) -- (2.4*\y,-0.4*\y)
				arc (0:-180:0.75*\y) -- (0.9*\y,0) -- (2.9*\y,2*\y);
				\draw[very thick, red, ->] (3.53*\y,1.13*\y) -- (3.37*\y,0.97*\y);
				\draw[very thick, red, ->] (1.65*\y,-0.4*\y) ++(-78:0.75*\y) arc (-78:-94:0.75*\y);
				\draw[very thick, red, ->] (1.77*\y,0.87*\y) -- (1.93*\y,1.03*\y);
				\node[red] at (3.84*\y,0.91*\y) {$\psi_s$};
				\node[red] at (1.19*\y,1.09*\y) {$\psi_s^{-1}$};
				
				\draw[very thick]
				(0.3*\y,0) -- (3*\y,0)
				(2*\y,2*\y) -- (4.7*\y,2*\y);
				
				\draw[red,fill=red] (2.9*\y,2*\y) circle (0.055);
				\draw[red,fill=red] (4.4*\y,2*\y) circle (0.055);
				\draw[thin,red] (2.9*\y,2*\y) -- (2.2*\y,1.85*\y)
				node[left,inner sep=2pt] {$f(p_i)$};
				\node[red] at (4.71*\y,1.78*\y) {$p_i$};
				\draw[red,fill=red] (0.9*\y,0) circle (0.055);
				\draw[red,fill=red] (2.4*\y,0) circle (0.055);
				\draw[thin,red] (0.9*\y,0) -- (0.525*\y,0.15*\y);
				\draw[thin,red] (2.4*\y,0) -- (2.8*\y,0.15*\y);
				\node[red] at (0.335*\y,0.28*\y) {$q_{a+1-t}$};
				\node[red] at (2.94*\y,0.28*\y) {$q_j$};
				
				\draw[dashed]
				(2.45*\y,3.58*\y) -- (2.45*\y,3.82*\y)
				(3.35*\y,3.58*\y) -- (3.35*\y,3.82*\y)
				(4.55*\y,3.58*\y) -- (4.55*\y,3.82*\y)
				(0.45*\y,-1.82*\y) -- (0.45*\y,-1.58*\y)
				(1.65*\y,-1.82*\y) -- (1.65*\y,-1.58*\y)
				(2.55*\y,-1.82*\y) -- (2.55*\y,-1.58*\y);
				\draw[dashed,<->] (2.5*\y,3.7*\y) -- (3.3*\y,3.7*\y) node[midway,above] {$l$};
				\draw[dashed,<->] (3.4*\y,3.7*\y) -- (4.5*\y,3.7*\y) node[midway,above] {$r$};
				\draw[dashed,<->] (0.5*\y,-1.7*\y) -- (1.6*\y,-1.7*\y) node[midway,below] {$r$};
				\draw[dashed,<->] (1.7*\y,-1.7*\y) -- (2.5*\y,-1.7*\y) node[midway,below] {$l$};
			\end{scope}
		\end{tikzpicture}
		\caption{The definition of the injection $f$. The left figure illustrates the case $l\geq r$, in which $p_i$ and $f(p_i)$ are the endpoints of a bottom rainbow. The right illustrates the case the case $l<r$.}
		\label{fig:f}
	\end{figure}
		\item Suppose that $ l<r $.
		Write $j=a+t$, where $1\leq t\leq l$. Since $t\leq l<r\leq a$, we have $a<j<2a$. Thus $q_j$ is the right endpoint of a top rainbow. Tracing this rainbow from $q_j$, we reach its other endpoint $q_{a+1-t}$, which also lies in $S'_k$ since $t<r$. Therefore, we define $f(p_i)$ by tracing the path from $p_i$ to $q_j$, along the top rainbow to $q_{a+1-t}$, and then back to $S_k$ along the corresponding orbit path, that is,
		$$ f(p_i)=\psi_s^{-1}(q_{a+1-t}). $$
		As illustrated on the right side of in Figure \ref{fig:f}.
	\end{enumerate}
	In either case, the path from $p_i$ to $f(p_i)$ traverses exactly one rainbow from right to left. Since the Alexander grading is constant along each orbit path, Equation \eqref{eq:arcgrading} gives
	$$ F(f(p_i))=F(p_i)-1=g-1. $$
	Thus $f(p_i)\in\mathcal{N}\cap S_k$.
	Moreover, $f$ is injective, since distinct rainbows have disjoint endpoints and $\psi_s$ is bijective. Since $h$ is constant on $S_k$, we have $ h(f(p_i))=h(p_i) $.
	
	To compare the Maslov gradings, set
	$$ x_u=T^{-u}(p_i),\quad y_u=T^{-u}(f(p_i)),\ 0\leq u<h_k. $$
	Since $p_i$ and $f(p_i)$ belong to the same bunch, in either case, extending the corresponding rainbow along the two parallel orbit paths in the universal cover yields a bigon $\phi$ connecting lifts of $x_u$ and $y_u$. Since the intervening strips contain no basepoints, we have $ \mu(\phi) = n_z(\phi) + n_w(\phi) = 1 $. 
	Hence the relative Maslov and Alexander gradings of its endpoints agree. By \eqref{eq:arcgrading}, both gradings increase by one from left to right along each rainbow.
\end{proof}

\begin{cor}\label{cor:E0}
	Suppose that $E=0$. Then for each $ m \in \bbz$
	\begin{equation}\label{eq:cor:E0}
		\rk \hfkhat_{m-1}(K,g-1) \geq \rk \hfkhat_m(K,g).
	\end{equation}
	Moreover,
	$$ \rk \hfkhat (K,g-1) \geq \rk \hfkhat (K,g) + 1. $$
	In particular, the inequality \eqref{eq:cor:E0} is strict for at least one $ m \in \bbz $.
\end{cor}

\begin{proof}
	By Lemma \ref{lemma:E0injective}, the injection $ f:\mathcal{T} \to \mathcal{N} $ induces an injection
	$$ \widetilde{f}:
	\bigsqcup_{p_i\in\mathcal T}\mathcal{O}_\psi(p_i) \to \bigsqcup_{p_j\in\mathcal N}\mathcal{O}_\psi(p_j); \quad
	T^{-u}(p_i) \mapsto T^{-u}(f(p_i)), \quad 0\leq u<h(p_i). $$
	Since $\widetilde f$ decreases the Maslov grading by one, the inequality follows. It remains to show that $ r_{g-1}\geq r_g+1 $.
	
	Following $\beta$ in its oriented direction, we obtain a cyclic ordering of the orbits. Since $E=0$, the Alexander gradings of any two consecutive orbits differ by one. Thus, each orbit of grading $g$ is immediately followed by a distinct orbit of grading $g-1$.
	On the other hand, since $K$ is nontrivial, we have $-g<g-1$. Starting from an orbit of grading $-g$ and following $\beta$, we must encounter an orbit of grading $g-1$ before reaching the first orbit of grading $g$. This orbit is not among the successors of the orbits of grading $g$ counted above. Hence
	$$ |\mathcal{N}|\geq|\mathcal{T}|+1. $$
	Consequently, there is at least one point in $\mathcal{N}\setminus f(\mathcal{T})$. Since $f$ is injective and preserves the height of each orbit, we have
	$$ r_{g-1} =\sum_{p_i\in f(\mathcal{T})}h(p_i)
	+\sum_{p_i\in\mathcal{N}\setminus f(\mathcal{T})}h(p_i) \geq r_g+1.  $$
\end{proof} 

\begin{cor}\label{cor:E-1}
	The conclusions of Corollary \ref{cor:E0} also hold when $E=-1$.
\end{cor}

\begin{proof}
	Consider the geometric presentation associated with the standard diagram $ \mfd $
	$$ \pi_{\mfd}=\langle X,Y\,|\, R(X,Y)\rangle. $$
	Applying the substitution $ X\mapsto X \Ym,\ Y\mapsto \Ym $, we obtain a new presentation
	$$ \pi_{\mfd^*}=\langle X,Y\,|\, R^*(X,Y)\rangle, $$
	where $R^*(X,Y)$ is the cyclically reduced form of $R(X\Ym,\Ym)$. Indeed, $ \pi_{\mfd^*}$ is associated with the standard diagram $ \mfd^*= \mfd (a,c,b,d') $ of the mirror image $ K^* $, as described in Section \ref{sec:prelimi}.
	
	Since the exponent sums of $X$ and $Y$ in $R(X,Y)$ are $1$ and $E$, respectively, the exponent sum of $Y$ in $R^*(X,Y)$ is
	$$ E^*=-1-E=0. $$
	By the symmetries of knot Floer homology \cite{OS04b},
	$$ \rk \hfkhat_m(K,j) = \rk \hfkhat_{2j-m}(K^*,j). $$
	Applying Corollary \ref{cor:E0} to $K^*$ with Maslov grading $2g-m$ gives the desired conclusions.
\end{proof}

For arbitrary $E$, the substitution $X\mapsto XY^{-E}$ makes the exponent sum of $Y$ in the resulting relator zero. However, the local subwords corresponding to vertical lines and slash lines become $XY^{-E}X$ and $XY^{-E-1}X$, respectively. Thus, the resulting relator need not correspond to a standard (1,1) diagram, and the preceding argument based on the decomposition of orbit paths into bunches is no longer directly applicable. We therefore treat the case $E\notin\{0,-1\}$ by a different method.


\subsection{The case $ E \notin \{ 0, -1\} $}\label{subsec:E&E'}\hfill

In this case, by Equation \eqref{eq:arcgrading}, the changes in the Alexander grading from bottom to top along a vertical line and a slash line are $E$ and $E+1$, respectively. In particular, they are both nonzero and have the same sign.

For each $j\in\mathbb Z$, let
$$ \mathcal{P}_j = \{x\in\alpha\cap\beta \,|\, F(x)=j\}. $$
In this case, every point of $\mathcal{P}_g$ is the right endpoint of a rainbow. This observation gives the following injection.

\begin{lemma}\label{lemma:Einjective1}
	Suppose that $E\notin\{0,-1\}$. Then there exists an injection
	$$ f_\beta:\mathcal{P}_g \to \mathcal{P}_{g-1} $$
	satisfying the following properties.
	\begin{enumerate}
		\item For each $x\in\mathcal{P}_g$, the points $x$ and $f_\beta(x)$ are consecutive along $\beta$.
		
		\item There exist two disjoint adjacent intervals $I$ and $J$, each consisting of $a$ consecutive intersection points along $\alpha$, such that
		$$ \mathcal{P}_g\subseteq I,\quad f_\beta(\mathcal{P}_g)\subseteq J. $$
		
		\item For each $ x\in\mathcal P_g $, $ M(x)-M(f_\beta(x))=1 $.
	\end{enumerate}
	Similarly, there exists an injection
	$$ f_\beta^-:\mathcal{P}_{-g} \to \mathcal{P}_{-g+1} $$
	satisfying (1) and (2) with $\mathcal{P}_g$ and $\mathcal{P}_{g-1}$ replaced by $\mathcal{P}_{-g}$ and $\mathcal{P}_{-g+1}$, respectively. Moreover,
	$ M(f_\beta^-(x))-M(x)=1 $ for every $ x\in\mathcal{P}_{-g}$.
\end{lemma}

\begin{proof}
	We distinguish two cases according to the sign of $E$.
	\begin{enumerate}
		\item\label{case:E+} If $E\geq1$.
		The Alexander grading strictly increases from bottom to top along each vertical line and each slash line. Thus every point of $\mathcal{P}_g$ must be an endpoint of a bottom rainbow. On the other hand, the Alexander grading increases by one from left to right along each rainbow, it must be the right endpoint of a bottom rainbow. Consequently,
		$$ \mathcal{P}_g \subseteq \{p_{a+b+1},\ldots,p_s\}. $$
		For each $p_i\in\mathcal{P}_g$, define
		$$ f_\beta(p_i)=p_{s+b+1-i}. $$
		By Equation \eqref{eq:arcgrading}, we have
		$$ F(p_{s+b+1-i})=F(p_i)-1=g-1. $$
		Thus $f_\beta$ is an injection from $\mathcal{P}_g$ into $\mathcal{P}_{g-1}$, and $p_i$ and $f_\beta(p_i)$ are consecutive along $\beta$.
		The right and left endpoints of the bottom rainbows form two disjoint adjacent intervals along $\alpha$. Let
		$$ I=\{p_{a+b+1},\ldots,p_s\}, \quad
		J=\{p_{b+1},\ldots,p_{a+b}\} $$
		Each consists of $a$ consecutive intersection points, and $ \mathcal{P}_g\subseteq I, \ f_\beta(\mathcal{P}_g)\subseteq J $.
		
		\item\label{case:E-} If $E\leq-2$.
		The Alexander grading strictly decreases from bottom to top along each vertical line and each slash line. By the same argument as in Case \eqref{case:E+}, every point of $ \mathcal{P}_g $ is the right endpoint of a top rainbow. Thus
		$$ \mathcal{P}_g\subseteq\{q_{a+1},\ldots,q_{2a}\}. $$
		For each $q_j\in\mathcal{P}_g$, define
		$$ f_\beta(q_j)=q_{2a+1-j}. $$
		By Equation \eqref{eq:arcgrading},
		$$ F(q_{2a+1-j})=F(q_j)-1=g-1. $$
		Taking
		$$ I=\{q_{a+1},\ldots,q_{2a}\},\qquad
		J=\{q_1,\ldots,q_a\}, $$
		we obtain the desired injection as in Case \eqref{case:E+}.
	\end{enumerate}
	In both cases, the points $ x $ and $ f_{\beta}(x) $ are two endpoints of a rainbow. It follows immediately that $ M(x)-M(f_\beta(x))=1 $.
	
	Similarly, every point of $ \mathcal{P}_{-g} $ is the left endpoint of a top rainbow in Case \eqref{case:E+} and of a bottom rainbow in Case \eqref{case:E-}. Mapping each such point to the right endpoint of the same rainbow defines an injection
	$$ f_\beta^-:\mathcal{P}_{-g} \to \mathcal{P}_{-g+1} $$
	that increases the Alexander and Maslov gradings by one. 
\end{proof}

We now interchange the roles of $\alpha$ and $\beta$ in the Heegaard diagram, keeping the orientation of the torus and the basepoints fixed. Since the original diagram is reduced, the diagram obtained by interchanging $\alpha$ and $\beta$ is also reduced.
Cutting along $\beta$, we obtain an annulus in which the returning arcs on each boundary component form a single nested family, since every innermost bigon contains a basepoint. 
Thus the diagram can be put in standard form while preserving the adjacency of intersection points along both curves.
Orient the two curves so that their algebraic intersection number in the new order is $1$. Denote by $E'$, $F'$ and $ M' $ the corresponding parameter, Alexander grading and Maslov grading, respectively.

Interchanging $\alpha$ and $\beta$ reverses both the relative Alexander and Maslov gradings. Indeed, a half-turn of the domain of a Whitney disk from $x$ to $y$ gives a Whitney disk from $y$ to $x$ in the new diagram, preserving its Maslov index and its multiplicities at the basepoints. Thus
$$ F'(x)-F'(y)=F(y)-F(x), \quad M'(x)-M'(y)=M(y)-M(x). $$
By the symmetric normalization of the Alexander grading and the duality of the Heegaard Floer complexes \cite{OS04b}, we obtain $ F'(x)=-F(x), \ M'(x)=-M(x) $.

Suppose that $ E,E'\notin\{0,-1\} $. Applying Lemma \ref{lemma:Einjective1} to the original diagram, we obtain an injection
$$ f_\beta: \mathcal{P}_g \to \mathcal{P}_{g-1}. $$
Since the Alexander grading $F'$ on the new diagram satisfies $F'=-F$, we have
$$ \mathcal{P}_g=\{x\in\alpha\cap\beta\,|\, F'(x)=-g\},
\quad \mathcal{P}_{g-1}=\{x\in\alpha\cap\beta\,|\, F'(x)=-g+1\}. $$
Applying the last assertion of Lemma \ref{lemma:Einjective1} to the new diagram, we obtain another injection
$$ f_\alpha: \mathcal{P}_g \to \mathcal{P}_{g-1}. $$
Moreover, since $ M'=-M$, we have
$$ M(x) - M(f_\alpha(x)) = M'(f_\alpha(x)) - M'(x) = 1. $$
Hence both injections decrease the Maslov grading by one.

We now compare the images of these two injections. Note that $f_\beta$ pairs the endpoints of rainbows, whereas $f_\alpha$ pairs consecutive intersection points along $\alpha$. The only possible point common to both images is the left endpoint of the innermost rainbow in the corresponding family.

\begin{lemma}\label{lemma:differ2f}
	Suppose that $E,E'\notin\{0,-1\}$. Then the injections $f_\alpha$ and $f_\beta$ defined above satisfy
	$$ \left|f_\alpha(\mathcal{P}_g)\cap
	f_\beta(\mathcal{P}_g)\right|\leq 1. $$
\end{lemma}
\begin{proof}
	By Lemma \ref{lemma:Einjective1}, there exist two disjoint adjacent intervals $I$ and $J$, each consisting of $a$ consecutive intersection points along $\alpha$, such that
	$$ \mathcal{P}_g\subseteq I,\quad f_\beta(\mathcal{P}_g)\subseteq J. $$
	Suppose that $ y=f_\alpha(x_1)=f_\beta(x_2) $ for some $x_1,x_2\in\mathcal{P}_g$. In particular, $ x_1 \in I $, $y\in J$. On the other hand, by Lemma \ref{lemma:Einjective1} applied to the diagram obtained by interchanging $\alpha $ and $\beta$, the points $x_1$ and $y$ are consecutive along $\alpha$.
	Since $\alpha\cdot\beta=1$, the number $n$ of intersection points is odd. Hence
	$$ |I\cup J|=2a<n. $$
	That is, $ I\cup J $ does not contain all the intersection points. Consequently, there is exactly one point in $J$ adjacent to a point in $I$ along $\alpha$. This point is precisely the left endpoint of the innermost rainbow in the family defining $f_\beta$. Thus $y$ is unique.	
\end{proof}

\begin{cor}\label{cor:Eother}
	Suppose that $E,E'\notin\{0,-1\}$. Then
	$${r_{g-1}\geq2r_g-1.}
	$$
\end{cor}

\begin{proof}
	Since $f_\alpha$ and $f_\beta$ are injective, Lemma \ref{lemma:differ2f} gives
	$$ \begin{aligned}
		r_{g-1} & \geq |f_\alpha(\mathcal{P}_g)\cup f_\beta(\mathcal{P}_g)| \\
		& \geq |f_\alpha(\mathcal{P}_g)|+|f_\beta(\mathcal{P}_g)|-1 =2r_g-1.
	\end{aligned}  $$ 
\end{proof}

\begin{proof}[Proof of Theorem \ref{thm:main1}]
	If $ E\in\{0,-1\} $, the result follows from Corollaries \ref{cor:E0} and \ref{cor:E-1}. If $ E'\in\{0,-1\} $, apply the same corollaries to the diagram obtained by interchanging $\alpha$ and $\beta$ and use the symmetries of knot Floer homology as in the proof of Corollary \ref{cor:E-1}. In either case, the inequality is strict for at least one $ m $.
	
	Suppose that $ E, E' \notin\{0,-1\} $. By Lemma \ref{lemma:Einjective1}, there exists an injection $f_\beta: \mathcal{P}_g \to \mathcal{P}_{g-1} $ which decreases the Maslov grading by one. Hence, for each $ m \in\bbz $,
	$$ \rk\hfkhat_{m-1}(K,g-1) \geq \rk\hfkhat_m(K,g). $$
	Moreover, if $K$ is nonfibered, then $r_g\geq2$. By Corollary \ref{cor:Eother},
	$$ r_{g-1}\geq 2r_g-1 \geq r_g+1. $$
	This completes the proof.
\end{proof}

Now, we proof the Corollary \ref{cor:n<+8}. The key observation is that, if $ \hfkhat (K,g) $ is nonzero in two Maslov gradings of opposite parity, then so is $ \hfkhat (K,g-1) $.

\begin{proof}[Proof of Corollary \ref{cor:n<+8}]
	It is well known that the Alexander polynomial of a fibered knot is monic. Conversely, suppose $ K $ is not fibered and $ \Delta_K(t) $ is monic, then $ r_g \geq 2 $ and $ |a_m| =1 $. Since $ g\geq m $, we have $|a_g|\leq 1 $, where we set $a_j=0 $ for $ |j|>m $.
	
	By the fact that the knot Floer homology is a categorification of the Alexander polynomial, we have
	$$ r_j \geq |a_j|, \quad r_j \equiv |a_j| \pmod {2}, \ j = -g, \cdots, g. $$
	Note that $ r_j = |a_j| $ if and only if $ \hfkhat (K,j) $ is supported in Maslov gradings of the same parity.
	Since $ r_g \geq 2 > |a_g| $, we have
	$$ r_g-|a_g|\geq2, $$
	and $ \hfkhat (K,g)$ is nonzero in two Maslov gradings of opposite parity. By Theorem \ref{thm:main1}, the same holds for $ \hfkhat (K,g-1)$. It implies that
	$$ r_{g-1}-|a_{g-1}|\geq2. $$
	Recall that for a (1,1) knot, $ 2a+b+c $ is the total rank of its knot Floer homology $ \hfkhat (K) $.
	Since $g\geq m\geq2$, the symmetries of knot Floer homology and the Alexander polynomial give
	$$ \begin{aligned}
		2a+b+c-\sum_i|a_i| & = \sum_i(r_i-|a_i|)\\
		&\geq2(r_g-|a_g|) +2(r_{g-1}-|a_{g-1}|)\\
		&\geq8,
	\end{aligned} $$
	contradicting the hypothesis.
\end{proof}

The following example illustrates the role of the diagram parameters in the fiberedness criterion of Corollary \ref{cor:n<+8}.

\begin{example}
	Consider the two $(1,1)$ knots $K_1$ and $K_2$ in $ S^3 $ represented by the standard diagrams
	$$ \mfd_1= \mfd\bigl(4,5,(1,3),(10,3)\bigr),\quad \mfd_2=\mfd\bigl(10,11,(1,2),(17,14)\bigr). $$
	Both knots have genus $3$ and the same Alexander polynomial
	$$ \Delta(t)=-t^3+2t^2-2t+3-2t^{-1}+2t^{-2}-t^{-3}, $$
	which is monic. In particular,
	$$\sum_{i=-3}^{3}|a_i|=13. $$
	For $K_1$, we have $ n=19<13+8 $. Corollary \ref{cor:n<+8} implies that $K_1$ is fibered.
	For $K_2$, we have $n=45$, so Corollary \ref{cor:n<+8} does not apply. A direct computation using Equation \eqref{eq:arcgrading} gives
	$$ \mathcal{P}_3=\{p_2,p_{43},p_{45}\}. $$
	Hence $ r_3 (K_2) =3 $, and $K_2$ is nonfibered.
\end{example}

\section{the third-to-top term}\label{sec:r_g-2}

We now prove Theorem \ref{thm:r_g-2} by extending the geometric construction of Section \ref{sec:proofmain} to the third-to-top Alexander grading.

\begin{proof}[Proof of Theorem \ref{thm:r_g-2}]
	If $g=1$, then $r_{g-2}=r_{-1}=r_1$ by the symmetry of knot Floer homology. Henceforth, assume that $g\geq2$. We distinguish two cases.
	
	\begin{enumerate}
		\item \label{case:r_g-2_0} Either $E$ or $E'$ belongs to $\{0,-1\}$.
		
		Suppose first that $E\in\{0,-1\}$. By \eqref{eq:arcgrading}, the Alexander grading changes by $0$ or $\pm1$ between any two consecutive intersection points along $\beta$.
		Choose $x\in\mathcal{P}_g$ and $y\in\mathcal P_{-g}$. The points $x$ and $y$ divide $\beta$ into two arcs with disjoint interiors. Traversing either arc from $x$ to $y$, the Alexander grading must attain every integer between $g$ and $-g$. 
		In particular, as $ -g<g-2<g $, each arc contains an intersection point of Alexander grading $g-2$ in its interior. Consequently,
		$$ r_{g-2}\geq2. $$
		If $E'\in\{0,-1\}$, applying the same argument after interchanging $\alpha$ and $\beta$ gives $ r_{2-g}\geq 2 $, since $F'=-F$. The conclusion follows from the symmetry of knot Floer homology.
		
		\item\label{case:r_g-2_EE'} $E,E'\notin\{0,-1\}$.
		
		Recall that interchanging $\alpha$ and $\beta$ gives an injection
		$$ f_\alpha: \mathcal{P}_g \to \mathcal{P}_{g-1}. $$ 
		By property (2) of Lemma \ref{lemma:Einjective1} applied to the new diagram, there exist two disjoint adjacent intervals $I'$ and $J'$ along $\beta$ such that
		$$ \mathcal{P}_g\subseteq I',\quad f_\alpha(\mathcal{P}_g)\subseteq J'. $$ 
		Let $a'$ denote the number of bottom rainbows in the new diagram. Since $|I'|=|J'|=a'$ and $n$ is odd, we have 
		$|I'\cup J'|<n $. Thus, as in the proof of Lemma \ref{lemma:differ2f}, at most one point of $f_\alpha(\mathcal{P}_g)$ is adjacent to a point of $\mathcal{P}_g$ along $\beta$. 
		Let
		$$ \mathcal{Q}=\{ y \in f_\alpha(\mathcal{P}_g) \,|\,
		y\text{ is not adjacent to any point of }\mathcal P_g
		\text{ along }\beta \}. $$
		Since $f_\alpha$ is injective, we have $ |\mathcal{Q}|\geq r_g-1 $. 
		We now return to the original diagram obtained by cutting along $\alpha$, and then construct an injection
		$$ \phi: \mathcal{Q} \to \mathcal{P}_{g-2}. $$
		By the definition of $\mathcal{Q}$, no point of $\mathcal{Q}$ is adjacent to a point of $\mathcal{P}_g$ along $\beta$. Moreover, since $E\notin\{0,-1\}$, any two consecutive intersection points along $\beta$ have distinct Alexander gradings. Hence both points adjacent to any $x\in \mathcal{Q}$ along $\beta$ have Alexander gradings at most $g-2$.
		
		\begin{enumerate}
			\item\label{case:E+_r_g-2} If $E\geq1$.
			Since the Alexander grading strictly increases from bottom to top along each vertical line and each slash line, no point of $\mathcal{Q}$ can be the bottom endpoint of either type of line. Similarly, no point of $\mathcal{Q}$ can be the left endpoint of a bottom rainbow. Thus every point of $\mathcal{Q}$ is the right endpoint of a bottom rainbow. In particular,
			$$ \mathcal{Q}\subseteq\{p_{a+b+1},\ldots,p_s\}. $$
			Following the bottom rainbow from each $p_i\in \mathcal{Q}$ to its left endpoint, we define
			$$ \phi(p_i)=p_{s+b+1-i}. $$
			As illustrated on the left side of in Figure \ref{fig:phi}.
			
			\begin{figure}[htbp]
				\centering
				\begin{tikzpicture}
					\def\y{.85}
					\begin{scope}
						
						\draw[draw=none, fill=green!10]
						(2.55*\y,0) -- (2.55*\y,0.5*\y)
						arc (0:180:2.55*\y) -- (-2.55*\y,0)
						-- (-1.35*\y,0) -- (-1.35*\y,0.5*\y)
						arc (180:0:1.35*\y) -- (1.35*\y,0) -- cycle;
						
						\draw[very thick, blue]
						(2.55*\y,0) -- (2.55*\y,0.5*\y)
						arc (0:180:2.55*\y) -- (-2.55*\y,0)
						(0.5*\y,0) -- (0.5*\y,0.5*\y)
						arc (0:180:0.5*\y) -- (-0.5*\y,0);
						\draw[blue]
						(1.35*\y,0) -- (1.35*\y,0.5*\y)
						arc (0:180:1.35*\y) -- (-1.35*\y,0);
						
						\draw[very thick] (-3.08*\y,0) -- (3.08*\y,0)
						node[right,inner sep=2pt] {$\alpha$};
						\draw (0,0.5*\y) circle (0.07);
						\node at (0,0.235*\y) {$w$};
						
						\draw[red, fill=red] (-2.55*\y,0) circle (0.05);
						\draw[red, fill=red] (-1.35*\y,0) circle (0.05);
						\draw[red, fill=red] (1.35*\y,0) circle (0.05);
						\draw[red, fill=red] (2.55*\y,0) circle (0.05);
						\node[red] at (-2.55*\y,-0.32*\y) {$f_\beta(x)$};
						\node[red] at (-1.35*\y,-0.32*\y) {$\phi(y)$};
						\node[red] at (1.35*\y,-0.32*\y) {$y$};
						\node[red] at (2.55*\y,-0.32*\y) {$x$};
						
						\draw[thick, red, ->] (2.4*\y,0.22*\y) -- (1.5*\y,0.22*\y);
						\node[red] at (1.95*\y,0.51*\y) {$f_\alpha$};
						
						\draw[thick, red, ->] (0,0.5*\y) ++(79:2.74*\y) arc (79:101:2.74*\y);
						\node[red] at (0,3.53*\y) {$f_\beta$};
						
						\draw[thick, red, ->] (0,0.5*\y) ++(71:1.55*\y) arc (71:109:1.55*\y);
						\node[red] at (0,2.36*\y) {$\phi$};
					\end{scope}
					
					\begin{scope}[shift={(7.2*\y,3.2*\y)}]
						
						\draw[draw=none, fill=green!10]
						(2.55*\y,0) -- (2.55*\y,-0.5*\y)
						arc (0:-180:2.55*\y) -- (-2.55*\y,0)
						-- (-1.35*\y,0) -- (-1.35*\y,-0.5*\y)
						arc (-180:0:1.35*\y) -- (1.35*\y,0) -- cycle;
						
						\draw[very thick, blue]
						(2.55*\y,0) -- (2.55*\y,-0.5*\y)
						arc (0:-180:2.55*\y) -- (-2.55*\y,0)
						(0.5*\y,0) -- (0.5*\y,-0.5*\y)
						arc (0:-180:0.5*\y) -- (-0.5*\y,0);
						\draw[blue]
						(1.35*\y,0) -- (1.35*\y,-0.5*\y)
						arc (0:-180:1.35*\y) -- (-1.35*\y,0);
						
						\draw[very thick] (-3.08*\y,0) -- (3.08*\y,0)
						node[right,inner sep=2pt] {$\alpha$};
						\draw[fill=black] (0,-0.5*\y) circle (0.07);
						\node at (0,-0.235*\y) {$z$};
						
						\draw[red, fill=red] (-2.55*\y,0) circle (0.05);
						\draw[red, fill=red] (-1.35*\y,0) circle (0.05);
						\draw[red, fill=red] (1.35*\y,0) circle (0.05);
						\draw[red, fill=red] (2.55*\y,0) circle (0.05);
						\node[red] at (-2.55*\y,0.32*\y) {$f_\beta(x)$};
						\node[red] at (-1.35*\y,0.32*\y) {$\phi(y)$};
						\node[red] at (1.35*\y,0.32*\y) {$y$};
						\node[red] at (2.55*\y,0.32*\y) {$x$};
						
						\draw[thick, red, ->] (2.4*\y,-0.22*\y) -- (1.5*\y,-0.22*\y);
						\node[red] at (1.95*\y,-0.51*\y) {$f_\alpha$};
						
						\draw[thick, red, ->] (0,-0.5*\y) ++(-79:2.74*\y) arc (-79:-101:2.74*\y);
						\node[red] at (0,-3.53*\y) {$f_\beta$};
						
						\draw[thick, red, ->] (0,-0.5*\y) ++(-71:1.55*\y) arc (-71:-109:1.55*\y);
						\node[red] at (0,-2.36*\y) {$\phi$};
					\end{scope}
				\end{tikzpicture}
				\caption{The definition of $\phi$. Here $ x\in\mathcal{P}_g$ and $ y = f_\alpha(x)\in \mathcal{Q} $.
				The left figure illustrates the case $E\geq 1$, in which
				$y$ is the right endpoint of a bottom rainbow.
				The right figure illustrates the case $E\leq -2$.
				In both cases, $\phi(y)$ is the left endpoint of the rainbow.}
				\label{fig:phi}
			\end{figure}
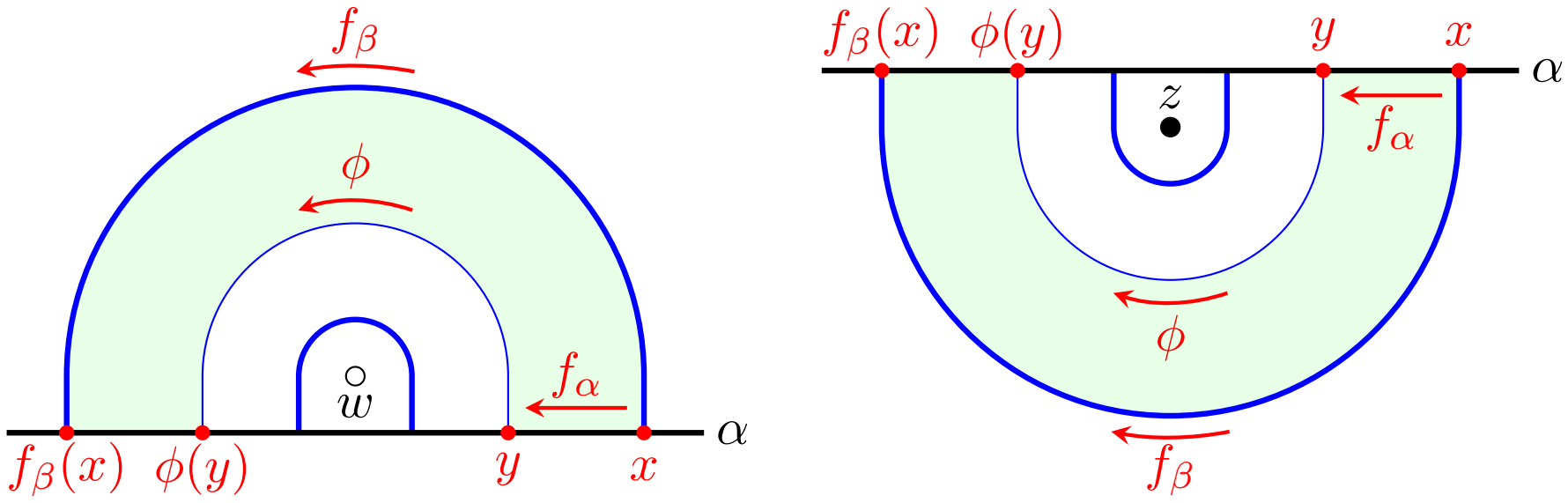
			
			\item\label{case:E-_r_g-2} If $E\leq-2$.
			In this case, the Alexander grading strictly decreases from bottom to top along each vertical line and each slash line. By the same argument as in Case \eqref{case:E+_r_g-2}, every point of $\mathcal{Q}$ is the right endpoint of a top rainbow. Thus
			$$ \mathcal{Q}\subseteq\{q_{a+1},\ldots,q_{2a}\}. $$
			For each $ q_j\in \mathcal{Q}$, define
			$$ \phi(q_j)=q_{2a+1-j}. $$
			As illustrated on the right side of in Figure \ref{fig:phi}.
		\end{enumerate}
		In either case, $\phi$ maps the right endpoint of a rainbow to its left endpoint. Thus, by Equation \eqref{eq:arcgrading},
		$$ F(\phi(y))=F(y)-1=g-2 $$
		for every $ y\in \mathcal{Q} $. Moreover, $\phi$ is injective since distinct rainbows have disjoint endpoints. Therefore,
		$$ r_{g-2}\geq |\mathcal{Q}|\geq r_g-1. $$
	\end{enumerate}
	Combining the two cases, we obtain
	$$ r_{g-2}\geq\min\{r_g-1,2\}. $$
\end{proof}

It is natural to ask whether the preceding argument can be extended to obtain a lower bound for $r_{g-3}$ in terms of $r_g$. However, the construction in Case \eqref{case:r_g-2_EE'} cannot be iterated directly.
Indeed, let $y=f_\alpha(x)\in \mathcal{Q}$ for some $x\in\mathcal{P}_g$. Since $x$ and $y$ are consecutive along $\alpha$ and are the right endpoints of two rainbows in the same family, their corresponding left endpoints $f_\beta(x)$ and $\phi(y)$ are also consecutive along $\alpha$. Note that
$$ F(f_\beta(x))=g-1,\qquad F(\phi(y))=g-2. $$
Thus $\phi(y)$ is adjacent to $f_\beta(x)$ along $\alpha$ and to $y$ along $\beta$, and both of these points have Alexander grading $g-1$. Consequently, the argument used to construct $\phi$ can no longer be applied.

As we shall see in Example \ref{eg:r_g-3vanish}, $r_{g-3}$ may vanish even when $r_g$, $r_{g-1}$ and $r_{g-2}$ are simultaneously arbitrarily large.

\section{Examples}\label{sec:examples}

In this section, we present three families of nonfibered (1,1) knots illustrating the applicability and sharpness of our results. 


\begin{example}\label{eg:unknown}
	For each integer $m\geq2$, consider the standard diagram
	$$ \mfd_m = \mfd \bigl(9,6,(m,3m+1),(23,1)\bigr). $$
	Let $s=2a+b=24$, we have
	$$ S_1=\{p_1,\cdots,p_{23}\},\quad S_2=\varnothing,\quad S_3=\{p_{24}\}. $$
	By Proposition \ref{prop:psi},
	$$ \psi_s(p_i)=
	\begin{cases}
		q_{i+1},& 1\leq i\leq23,\\
		q_1,& i=24.
	\end{cases} $$
	Following the notation of \cite{CY26}, the corresponding reduced length and sign parameters are
	$$ \vec L=(1,3),\qquad \vec\Delta=(-3,1). $$
	Since the connections between the orbits are independent of $m$, it suffices to trace the diagram once for the entire family. 
	Tracing the diagram, we find that all 24 orbits form a single curve. Thus $\beta$ is connected. Moreover,
	$$ \alpha\cdot\beta =\vec\Delta\cdot\vec H =-3m+(3m+1)=1. $$
	Hence $ \mfd_m $ represents a (1,1) knot $ K_m $ in $ S^3 $.
	Summing the changes in the Alexander grading along $\beta$ according to Equation \eqref{eq:arcgrading}, we obtain
	$$1+1-2(E+1)+3E=0, $$
	where the four terms correspond to the top rainbows, bottom rainbows, slash lines and vertical lines, respectively. Hence $E=0$, and the Alexander grading is constant on each orbit.
	A direct computation of the relative Alexander gradings of the $24$ orbit representatives gives
	\[
	\max_{p_i\in S}F(p_i)-\min_{p_i\in S}F(p_i)=4.
	\]
	Thus $g(K_m)=2$. Taking the heights of the corresponding orbits into account, we obtain
	\[
	(r_2,r_1,r_0)=(2m,6m,10m+1).
	\]
	In particular, $K_m$ is nonfibered, and the Alexander polynomials are
	\[
	\Delta_{K_m}(t)=4m+1-2m(t+t^{-1}).
	\]
	Thus the knots $K_m$ are pairwise distinct.
	
\end{example}

We compare this family with several known results concerning the next-to-top Alexander grading.

\begin{enumerate}
	\item The local intersection signs determine the Maslov grading modulo 2, up to an overall shift. In the top Alexander grading, there are $m$ positive and $m$ negative intersection points. Thus
	$$ \dim_{\bbq} \hfkhat _{{\rm even}}(K_m,2) = \dim_{\bbq} \hfkhat _{{\rm odd}}(K_m,2)=m. $$
	Consequently, none of these knots satisfies the single-parity hypothesis of \cite[Theorem 1.1]{Ni22b}.
	
	\item By \cite[Theorem 2.6]{Ni09a}, the rank of the top Alexander grading of a knot represented by a closed $3$-braid is at most two. Since $r_2=2m\geq4$, none of the knots $K_m$ can be represented by a closed $3$-braid. Hence \cite[Corollary 1.3]{Chen25} does not apply.
	
	\item Observe that
	$$ \sum_{j=-2}^{2}(-1)^j r_j =2r_2-2r_1+r_0 =2m+1>1. $$
	By \cite[Proposition 4.3 and the proof of Corollary 4.5]{Zhu26}, if either the oriented or the unoriented $U$-torsion order were one, then $ \hfkhat (K_m;\bbf_2) $ would admit a differential reversing the parity of the Alexander grading and having one-dimensional homology. This would imply that
	$$ \left|\sum_{j=-2}^{2}(-1)^j r_j\right|=1, $$
	a contradiction. Thus neither \cite[Theorem 1.2]{Zhu26} nor \cite[Theorem 1.6]{Zhu26} applies to this family.
\end{enumerate}

The following example shows that the lower bounds for $r_{g-1}$ and $r_{g-2}$ in Theorems \ref{thm:main1} and \ref{thm:r_g-2} are simultaneously sharp for arbitrarily large $r_g$.

\begin{example}\label{eg:sharp}
	For each integer $m\geq 2$, consider the standard diagram
	$$\mfd_m = \mfd \bigl(9,82,(1,m),(57,50)\bigr). $$
	The corresponding reduced length and sign parameters are $ \vec L=(1,m-1),\ \vec\Delta=(1,0) $.
	In particular, $c=50m-43$ and $d=50m+7$.
	Tracing the diagram, we find that all 100 orbits form a single cycle. Thus $ \beta$ is connected. Moreover,
	$$ \alpha\cdot\beta =\vec\Delta\cdot\vec H =(1,0)\cdot(1,m)=1. $$
	Hence $ \mfd_m $ represents a (1,1) knot $ K_m $ in $ S^3 $.
	
	Among the 100 nonvertical arcs, 50 contribute $+1$ to $E$ and the remaining 50 contribute $-1$. Hence $E=0$, and the Alexander grading is constant on each orbit. 
	Tracing the orbits along $\beta$ and applying Equation \eqref{eq:arcgrading}, we find that the maximum and minimum Alexander gradings are attained at $p_{92}$ and $p_{66}$, respectively, with
	$$ F(p_{92})-F(p_{66})=14. $$
	Consequently, $g(K_m)=7$.
	The intersection points in the top three Alexander gradings are given by
	$$ \begin{aligned}
		\mathcal P_7&=\mathcal{O}_\psi(p_{92}),\\
		\mathcal P_6&=\mathcal{O}_\psi(p_{17})\sqcup \mathcal{O}_\psi(p_{91}),\\
		\mathcal P_5&=\mathcal{O}_\psi(p_{16})\sqcup \mathcal{O}_\psi(p_{49}).
	\end{aligned} $$
	Since $\vec h=(1,m+1,m)$, it follows that
	$$ 	r_7=m,\qquad r_6=m+1,\qquad r_5=2. $$
	Since $ r_7=m\geq2 $, the knot $K_m $ is nonfibered. Moreover, for every $m\geq3$, we have
	$$ r_6=r_7+1,\qquad r_5=\min\{r_7-1,2\}. $$
	Thus the lower bounds in Theorems \ref{thm:main1} and \ref{thm:r_g-2} are attained simultaneously.
\end{example}


We now construct a family of nonfibered (1,1) knots to show that $r_{g-3}$ may vanish even when the ranks in the top three Alexander gradings are arbitrarily large.

\begin{example}\label{eg:r_g-3vanish}
	Let $a\geq3$ be an odd integer and $b\geq3$ an integer. Consider the standard diagram
	$$ \mfd_{a,b} = \mfd \bigl(a,b,(1,b),(b+1,2a-1)\bigr). $$
	Set $s=2a+b$ and $\mathcal{O}_i=\mathcal{O}_\psi(p_i)$. Tracing $\beta$, we encounter $\mathcal{O}_1,\cdots,\mathcal{O}_b$, followed by the pairs
	$$ (\mathcal{O}_{b+1+2k},\mathcal{O}_{s-2k}),\qquad 0\leq k\leq a-1, $$
	in order of increasing $k$, before returning to $\mathcal{O}_1$. Since each of the $s$ orbits occurs exactly once, $\beta$ is connected.
	The corresponding reduced length and sign parameters are $ \vec L=(1,b-1),\ \vec\Delta=(b+1,-1) $. 
	Moreover,
	$$ \alpha\cdot\beta =\vec\Delta\cdot\vec H =(b+1)-b=1. $$
	Hence $ \mfd_{a,b} $ represents a (1,1)  knot $ K_{a,b} $ in $S^3$.
	We have
	$$ S_1=\{p_1,\ldots,p_{b+1}\},\quad S_2=\varnothing,\quad S_3=\{p_{b+2},\ldots,p_s\}. $$
	By Proposition \ref{prop:psi},
	$$ \psi_s(p_i)=
	\begin{cases}
		q_{i+2a-1},&1\leq i\leq b+1,\\
		q_{i-b-1},&b+2\leq i\leq s.
	\end{cases} $$
	Since $a$ is odd, each family of rainbows contributes $-1$ to $E$, while the $b$ slash lines contribute $-b$. Hence $ E=-b-2 $.
	
	Set $ A = F(p_1)=F(q_{2a}) $ and $ u_j = F(q_j) $. By Equation \eqref{eq:arcgrading}, we have
	$$ \begin{aligned}
		F(p_i) & =A-(i-1)(b+1), \quad && 1\leq i\leq b+1;  \\
		F(p_{b+1+j}) & =u_j-(b-1)(b+2), && 1\leq j\leq 2a-1.
	\end{aligned} $$
	Comparing the Alexander gradings at the endpoints of the top and bottom rainbows, we obtain
	$$ u_{2a+1-j}=u_j+1,\ 1\leq j\leq a; \quad 
	u_{2a-1-j}=u_j+1,\ 1\leq j\leq a-1. $$
	It follows that
	$$ u_{j+2}=u_j,\ 1\leq j\leq a-2; \quad u_a=u_{a-1}+1. $$
	Since $a$ is odd and $u_1=A-1$, we obtain
	$$ u_j=
	\begin{cases}
		A-1,&j\text{ odd},\\
		A-2,&j\text{ even},
	\end{cases}
	\quad 1\leq j\leq a. $$
	Thus the Alexander gradings of $q_1,\ldots,q_{2a}$ are $A,A-1$ and $A-2$, with multiplicities $(a+1)/2,a$ and $(a-1)/2$, respectively.
	
	The remaining intersection points have Alexander gradings of the form
	$$ \begin{aligned}
		&A-i(b+1), &&1\leq i\leq b,\\
		&u_j-k(b+2), &&1\leq j\leq 2a-1,\ 1\leq k\leq b-1.
	\end{aligned} $$
	Since $ u_j\geq A-2$, we have
	$$ u_j-(b-1)(b+2) \geq A-2-(b-1)(b+2) =A-b(b+1). $$
	Consequently, the maximum and minimum Alexander gradings are $A$ and $A-b(b+1)$, respectively. By symmetry,
	$$ g(K_{a,b})=A=\frac{b(b+1)}2. $$
	Moreover, we have
	$$ r_g=\frac{a+1}{2}, \quad r_{g-1}=a,\quad r_{g-2}=\frac{a-1}{2}, $$
	but
	$$ r_{g-j}=0,\ 3\leq j\leq b. $$
\end{example}
For this family of knots, we have
$$ r_{g-1}=2r_g-1,\qquad r_{g-2}=r_g-1. $$
Moreover, since $p_1$ and $p_2$ are consecutive along $\alpha$ and
$$ F(p_1)-F(p_2)=b+1>1, $$
applying Equation \eqref{eq:arcgrading} after interchanging $\alpha$ and $\beta$ gives $E'\notin\{0,-1\}$. Thus $E,E'\notin\{0,-1\}$, and the lower bounds in Corollary \ref{cor:Eother} and Case \eqref{case:r_g-2_EE'} of the proof of Theorem \ref{thm:r_g-2} are simultaneously sharp.

\end{document}